\documentclass[11pt]{article}

\usepackage[a4paper,top=28mm,bottom=25mm,left=26mm,right=26mm,headheight=14pt]{geometry}
\usepackage[T1]{fontenc}
\usepackage[utf8]{inputenc}
\usepackage{lmodern}
\usepackage{microtype}
\usepackage{graphicx}
\usepackage{amsmath,amssymb,amsthm,mathtools,bm,mathrsfs}
\usepackage{enumitem}
\usepackage[numbers,sort&compress]{natbib}
\usepackage[hidelinks]{hyperref}
\usepackage[nameinlink,noabbrev]{cleveref}
\usepackage{setspace}
\usepackage{fancyhdr}

\allowdisplaybreaks
\numberwithin{equation}{section}
\newtheorem{theorem}{Theorem}[section]
\newtheorem{proposition}{Proposition}[section]
\newtheorem{lemma}{Lemma}[section]
\newtheorem{corollary}{Corollary}[section]

\newtheorem{remark}{Remark}[section]
\theoremstyle{definition}
\newtheorem{definition}{Definition}[section]

\newcommand{\E}{\mathbb E}
\newcommand{\Pp}{\mathbb P}
\newcommand{\R}{\mathbb R}
\newcommand{\Zz}{\mathbb Z}
\newcommand{\N}{\mathbb N}
\newcommand{\Nzero}{\mathbb N_0}
\newcommand{\cF}{\mathcal F}
\newcommand{\cE}{\mathcal E}
\newcommand{\cG}{\mathcal G}
\newcommand{\cK}{\mathcal K}
\newcommand{\ind}{\mathbf 1}
\newcommand{\Var}{\operatorname{Var}}
\newcommand{\Cov}{\operatorname{Cov}}
\newcommand{\tr}{\operatorname{tr}}
\newcommand{\dk}{d_{\mathrm K}}
\newcommand{\dd}{\,\mathrm d}

\fancypagestyle{plain}{%
  \fancyhf{}\fancyfoot[C]{\thepage}}

\hypersetup{
  pdftitle={Berry--Esseen bounds for Lp(d)-near-epoch dependent random variables and their applications},
  pdfauthor={Chao Lu; Xue-Jun Wang; Zhuo-Song Zhang},
  pdfsubject={Complete revised manuscript with the core proof in Section 4 and a single theorem-organized appendix},
  pdfkeywords={near-epoch dependence, Berry--Esseen bound, Stein method, exchangeable pairs, implicit graph neural network, Anderson model, lacunary dynamical sums}
}

\begin{document}
\thispagestyle{plain}

\begin{center}

\vspace{1.25em}
{\LARGE\bfseries Berry--Esseen bounds for $L_p(d)$-near-epoch dependent random variables and their applications\par}
\vspace{1.15em}
{\large Chao Lu$^{1,2}$, Xue-Jun Wang$^{3}$ and Zhuo-Song Zhang$^{4,5,*}$\par}
\vspace{0.8em}
\begin{minipage}{0.93\textwidth}
\small
$^{1}$School of Mathematics and Physics, Anhui Jianzhu University, Hefei, China\\
$^{2}$Operations Research and Data Science Laboratory, Anhui Jianzhu University, Hefei, China\\
$^{3}$School of Big Data and Statistics, Anhui University, Hefei, China\\
$^{4}$Department of Statistics and Data Science, Southern University of Science and Technology, Shenzhen, China\\
$^{5}$Shenzhen International Center for Mathematics, Southern University of Science and Technology, Shenzhen, China\\[0.3em]
$^{*}$Corresponding author.
\end{minipage}
\end{center}

\vspace{1em}
\noindent\textbf{Abstract.}\quad
Near-epoch dependence provides a useful framework for studying sequences with infinite memory. Finite-range approximation may, however, introduce logarithmic factors into Berry–Esseen
bounds even when the approximation errors decay geometrically. We establish Berry–Esseen
bounds in the Kolmogorov distance for centered sequences that are uniformly $L_{p}$-near-epoch depedent on independent innovations, where $3\leq p\leq 4$. The sequences may be nonstationary and two sided, and the innovations need not be identically distributed. Under uniform $L_{p}$ moment bounds,
summable NED approximation errors, uniformly bounded weighted coordinate influences, and a positive lower limit of the covariance averages, we obtain a bound of order $n^{-(1-2/p)}$. A weighted
summability condition on the NED approximation errors provides a sufficient condition for the coordinate bound. In particular, for $p=4$, we obtain the optimal order $n^{-1/2}$ without a logarithmic
loss. The proof combines the exchangeable-pair approach of Stein’s method with a Doob decomposition and weighted convolution estimates for coordinate perturbations. Applications yield $n^{-1/2}$
bounds for mean pooling of implicit graph neural network equilibria on a path, Poisson-smoothed
spectral statistics of the one-dimensional Anderson model, and nonstationary lacunary sums.

\medskip
\noindent\textbf{Keywords.}~ $L_p(d)$-NED; Berry--Esseen bound; Stein method; Implicit graph neural network; Anderson model; Lacunary dynamical sums.

\medskip
\noindent\textbf{MSC (2020).}\quad 60F05; 60G10; 62E20; 60J05.

\section{Introduction}

The central limit theorem is one of the fundamental results in probability theory. The classical Berry--Esseen theorem, due to Berry \cite{Berry1941} and Esseen \cite{Esseen1942}, gives a quantitative bound on the error in the normal approximation to sums of independent random variables. For dependent sequences, obtaining such bounds requires quantitative control of the dependence among the summands. An observation may depend on infinitely many innovations, and changing one innovation may affect infinitely many observations. The challenge is to account for these effects without losing the rate of normal approximation.

Near-epoch dependence provides a useful framework for this purpose. It approximates each observation in an $L_p$ norm by a function of nearby innovations and measures the error as the approximation window increases. This framework includes a range of time-series and spatial models, and it is particularly useful when direct mixing conditions are difficult to verify; see, for example, Hansen \cite{Hansen1991}, H\"ormann \cite{Hormann2008}, Jenish and Prucha \cite{JenishPrucha2012}, and Li, Lu and Linton \cite{LiLuLinton2012}.

We first specify the form of near-epoch dependence used in this paper. Write $\Zz$ for the integers and $\Nzero=\{0,1,2,\ldots\}$. For a random variable $Y$ and $p\ge1$, let $\|Y\|_p=(\E|Y|^p)^{1/p}$. Given a sequence of innovations $\{\varepsilon_j:j\in\Zz\}$, define
\[
 \cF_{i,m}=\sigma(\varepsilon_j:|j-i|\le m),
 \qquad i\in\Zz,\quad m\in\Nzero.
\]

\begin{definition}\label{def:ned}
Let $p\ge1$ and let $\{X_i:i\in\Zz\}$ be a sequence of random variables in $L_p$. The sequence is said to be $L_p(d)$-near-epoch dependent, or $L_p(d)$-NED, on $\{\varepsilon_j:j\in\Zz\}$ if there exist constants $d_i>0$ and a nonnegative, nonincreasing function $\psi:\Nzero\to[0,\infty)$, with $\psi(m)\to0$, such that
\begin{equation}\label{1.1}
 \bigl\|X_i-\E(X_i\mid\cF_{i,m})\bigr\|_p
 \le d_i\psi(m),
 \qquad i\in\Zz,\quad m\in\Nzero.
\end{equation}
The approximation is uniform if $d:=\sup_{i\in\Zz}d_i<\infty$.
\end{definition}

Throughout this paper, the innovations are independent, but they need not be identically distributed. We allow each $X_i$ to depend on innovations on both sides of $i$, and neither stationarity nor causality is assumed. Geometric decay, $\psi(m)\le C\rho^m$ with $0<\rho<1$, and algebraic decay, $\psi(m)\le C(1+m)^{-a}$ with $a>0$, are two useful special cases.

Berry--Esseen bounds under weak dependence have been obtained by martingale methods, local-dependence arguments, and physical-dependence methods, among others; see Bolthausen \cite{Bolthausen1982}, Chen and Shao \cite{ChenShao2004}, Wu \cite{Wu2005}, and Jirak \cite{Jirak2016}. For NED sequences on independent innovations, a natural approach is to replace $X_i$ by $\E(X_i\mid\cF_{i,m})$, apply a finite-range normal approximation, and then control the remainder. If the approximation errors decay geometrically, balancing these errors may require a radius $m$ of order $\log n$. A bound whose dependence on $m$ is polynomial can then retain a logarithmic factor. This loss is a feature of that approximation argument, rather than an unavoidable consequence of infinite memory.

H\"ormann \cite{Hormann2009} obtained Berry--Esseen bounds by such an approximation in a framework that already allows nonstationary and noncausal sequences driven by independent, not necessarily identically distributed, innovations. Under his geometric-approximation and moment assumptions, his rate for $2<p\le3$ is $O((\log n)^{p-1}n^{1-p/2})$. Jirak \cite{Jirak2016} established optimal-order bounds for stationary causal processes under physical-dependence conditions. These results suggest the following question: under suitable moment and summability assumptions, can one retain the flexibility of two-sided, nonstationary NED sequences and obtain an $n^{-1/2}$ Kolmogorov bound without paying for an increasing approximation window?

Our main result answers this question under fourth moments and also gives an explicit bound for $3\le p\le4$. Let $\{X_i:i\in\Zz\}$ be centered and uniformly $L_p(d)$-NED on independent innovations, and let
\[
 S_n=\sum_{i=1}^nX_i,
 \qquad \sigma_n^2=\Var(S_n),
 \qquad W_n=S_n/\sigma_n
\]
whenever $\sigma_n^2>0$. Let $Z$ be a standard normal random variable with distribution function $\Phi$ and 
\[
 \dk(W_n,Z)
 =\sup_{x\in\R}\bigl|\Pp(W_n\le x)-\Phi(x)\bigr|.
\]
We assume throughout the statement below that
\( M_p:=\sup_{i\in\Zz}\|X_i\|_p<\infty\), \(d<\infty\) and \(\sum_{m=0}^{\infty}\psi(m)<\infty\). For each $j\in\Zz$, let $\varepsilon_j'$ be an independent copy of $\varepsilon_j$, independent of the entire innovation sequence. Choose versions of the $X_i$ measurable with respect to $\sigma(\varepsilon_j:j\in\Zz)$ and let $X_i^{\{j\}}$ be obtained by replacing only $\varepsilon_j$ by $\varepsilon_j'$. Define
\(
 \delta_{p,n}(r)
 =\max_{1\le i\le n}\bigl\|X_i-X_i^{\{i+r\}}\bigr\|_p\) and 
 \(D_{p,n}=\sum_{r\in\Zz}(1+|r|)\delta_{p,n}(r)\).  Thus $D_{p,n}$ measures the cumulative effect of single-coordinate changes, with larger weights assigned to more distant coordinates. 
 
 Finally, let
\(
 v_0=\liminf_{n\to\infty}
 \frac1n\sum_{i=1}^n\sum_{k\in\Zz}\Cov(X_i,X_{i+k}).
\)
The covariance series are absolutely convergent under the assumptions above. The condition $v_0>0$ ensures that the variance grows at least linearly for all sufficiently large $n$; existence of a limiting covariance average is not required.

Theorem~\ref{thm:p-moment} shows that, if $D_{p,n}<\infty$ for every $n$ and $v_0>0$, then, for all sufficiently large $n$,
\(
 \dk(W_n,Z)
 \le C_pD_{p,n}^{\,2}/(v_0n^{1-2/p}),
\)
where $C_p$ depends only on $p$. A useful sufficient condition for a uniform bound on $D_{p,n}$ is
\(
 \Psi_1:=\sum_{m=0}^{\infty}(m+2)\psi(m)<\infty.
\)
Indeed, Theorem~\ref{thm:p-moment} also gives
\(D_{p,n}\le 2M_p+4d\Psi_1\) and \( \dk(W_n,Z)
 \le C_p(M_p+d\Psi_1)^2/v_0n^{1-2/p}\) for all sufficiently large $n$. The direct condition on $D_{p,n}$ can be preferable when coordinate perturbations are easier to estimate than a weighted sum of the NED errors. We use this distinction in the lacunary application in Section~\ref{subsec:dyadic}. In particular, for $p=4$ and uniformly bounded $D_{4,n}$, the bound has the optimal order $n^{-1/2}$. The sufficient condition $\Psi_1<\infty$ holds for geometric decay and for algebraic decay $\psi(m)\le C(1+m)^{-a}$ with $a>2$. Consequently, the result gives the same order in $n$ as the classical independent-sum Berry--Esseen bound for a class of sequences with infinite memory. Here optimality refers to the order in $n$ at $p=4$; it does not assert sharpness of the moment or summability assumptions.

The comparison with earlier logarithmic bounds must take the moment assumptions into account. At $p=3$, H\"ormann's result gives $O((\log n)^2n^{-1/2})$ under his hypotheses, whereas our general bound with uniformly bounded $D_{3,n}$ gives $O(n^{-1/3})$. The improvement asserted here uses fourth moments: in models satisfying the assumptions of both results, our $p=4$ bound removes the logarithmic loss. Nonstationarity, noncausality, and non-identically distributed innovations are features of the framework, and are not additional generality relative to H\"ormann \cite{Hormann2009}. For $3\le p<4$, our contribution is the displayed explicit bound, without a claim that its rate is optimal.

The proof uses an unbounded exchangeable-pair inequality of Shao and Zhang \cite{ShaoZhang2019}, in the generalized-linearity formulation of Zhang \cite{Zhang2022}. The main step is a coordinate inequality for functionals of independent random elements. A finite-product approximation allows an exchangeable pair to be constructed by resampling one innovation. A Doob decomposition then separates the contributions of the individual coordinates, and weighted convolution estimates control the interactions of their perturbations. These estimates are uniform in the number of coordinates retained in the finite-product approximation. Passing to the full innovation sequence therefore introduces no additional dependence on the size of that approximation window into the final bound.

We present three applications at last: graph neural network equilibria on a path, Poisson-smoothed spectral statistics of the one-dimensional Anderson model, and nonstationary lacunary sums. Each illustrates a different way to verify the coordinate condition, demonstrating the scope of our main results. In each case, our main theorem yields a Berry--Esseen bound of order $n^{-1/2}$.

Throughout the paper, $\Zz$ and $\N$ denote the sets of integers and positive integers, respectively.  For a collection of random elements, $\sigma(\cdot)$ denotes the $\sigma$-field that it generates.  For a random variable or random vector $Y$ and $p\ge1$, $\|Y\|_p=(\E|Y|^p)^{1/p}$. For any  vector $u$, we denote  $\|u\|_{l^{q}}=\left(\sum_{j\in\mathbb{Z}}|u_{j}|^{q}\right)^{1/q}$. The symbol $\ind\{A\}$ denotes the indicator of an event $A$, while $\Var$ and $\Cov$ denote variance and covariance.  The random variable $Z$ is standard normal and $\Phi(z)=\Pp(Z\le z)$ is its distribution function.  For two $\sigma$-fields $\mathcal{A}$ and $\mathcal{B}$, $\mathcal{A}\vee\mathcal{B}:=\sigma(\mathcal{A}\cup\mathcal{B})$.  We write $U\stackrel d=V$ for equality in distribution, $a\wedge b=\min\{a,b\}$, $a_n=O(b_n)$ when $|a_n|/|b_n|$ is bounded, and $a_n\asymp b_n$ when there exist constants $0<C_{1}\le C_{2}<\infty$ such that $C_{1}b_n\le a_n\le C_{2}b_n$ for all sufficiently large $n$.  The space $\ell_q(\Zz)$ consists of real sequences with finite $\ell_q$ norm, and the discrete convolution is $(u*v)_j=\sum_{r\in\Zz}u_{j-r}v_r$. Let  $\Im w$ denotes the imaginary part of a complex number $w$.  The Kolmogorov distance is denoted by $\dk$.  $C,C_1,C_2,\ldots$ denote finite positive constants whose values may change from line to line, $C_p$ is a positive constant depending only on $p$.  

The remainder of the paper is organized as follows. Section~\ref{sec:main} states optimal  Berry--Esseen bounds for $L_{p}$-NED random variables. Section~\ref{sec:applications} gives the three applications. Section~\ref{sec:proofs} proves the main theorems, presents the Stein and coordinate arguments, and gives the main proof steps for Theorems~\ref{thm:implicit-gnn}--\ref{thm:dyadic-sums}.  In Appendix, we will present  some other the proof of other results.

\section{Main results}\label{sec:main}

In this paper, we introduce the following notations. Let $\{X_i,i\in\Zz\}$ be centered and $L_p(d)$-NED on the independent innovations $\{\varepsilon_j,j\in\Zz\}$, where $p$ is the same as in Definition~\ref{def:ned}. We  let,   for any $n\geq1$: 
\[
 S_n=\sum_{i=1}^nX_i,
~~
 \sigma_n^2=\Var(S_n),
~~
 W_n=S_n/\sigma_n,
\]
whenever $\sigma_n^2>0$. Put $\mathcal E=\sigma(\varepsilon_j:j\in\Zz)$ and fix $\mathcal E$-measurable versions of the variables. Let $\varepsilon_j'$ be an independent copy of $\varepsilon_j$, and let $X_i^{\{j\}}$ be obtained by replacing only $\varepsilon_j$ by $\varepsilon_j'$. For any $p>0$, we denote 
\(\delta_{p,n}(r)=\max_{1\le i\le n}
 \|X_i-X_i^{\{i+r\}}\|_p\) and \(D_{p,n}=\sum_{r\in\Zz}(1+|r|)\delta_{p,n}(r)\).
 
 Let $M_p=\sup_{i\in\Zz}\|X_i\|_p<\infty$, $d<\infty$, and $\Psi_1=\sum_{m=0}^{\infty}(m+2)\psi(m)$. Finally, define
\begin{equation}\label{eq:covariance-average}
 v_0=\liminf_{n\to\infty}
 \frac1n\sum_{i=1}^n\sum_{k\in\Zz}\Cov(X_i,X_{i+k}).
\end{equation}

\begin{theorem}\label{thm:p-moment}
If $\sum_{m\ge0}\psi(m)<\infty$, $D_{p,n}<\infty$ for every $n$, where  $3\le p\le4$, and $v_0>0$, then for all sufficiently large $n$,
\begin{equation}\label{eq:p-main-rate}
 \dk(W_n,Z)
 \le
 \frac{C_pD_{p,n}^{\,2}}{v_0 n^{1-2/p}}.
\end{equation}
If we further suppose  $\Psi_1<\infty$, then we have 
\begin{equation}\label{eq:p-ned-budget}
 D_{p,n}\le 2M_p+4d\Psi_1
\end{equation}
and hence
\begin{equation}\label{eq:p-ned-rate}
 \dk(W_n,Z)
 \le
 \frac{C_p(M_p+d\Psi_1)^2}{v_0 n^{1-2/p}}.
\end{equation}
\end{theorem}

\begin{remark}\label{rem:main-comparison}
H\"ormann \cite{Hormann2009} used one truncation scale and obtained an extra logarithmic factor for geometric NED. The proof of Theorem~\ref{thm:p-moment} sums all coordinate effects before applying Stein's method, so this factor disappears. Jirak \cite{Jirak2016} studied stationary causal processes under physical dependence. The present result also allows nonstationarity, two-sided dependence, and non-identically distributed innovations. The finite-product step uses the exchangeable-pair method of Shao and Zhang \cite{ShaoZhang2019}.
\end{remark}

\begin{corollary}\label{cor:benchmark}
\begin{enumerate}[label=\textup{(\roman*)}]
\item Suppose that for some fixed $m_0\in\N$ and $C_0<\infty$,
\( \psi(m)\le C_0\ind\{m<m_0\}\textrm{and~}M_4<\infty\), \eqref{eq:covariance-average} holds with $v_0>0$. Then, for all sufficiently large $n$,
\begin{equation}\label{eq:finite-memory-corollary}
 \dk(W_n,Z)
 \le
 \frac{C}{v_0\sqrt n}
 \left\{M_4+\frac{C_0d}{2}m_0(m_0+3)\right\}^2.
\end{equation}

\item Suppose that $\{X_i,i\in\Zz\}$ is strictly stationary, which  is uniformly $L_4(d)$-NED on independent innovations, and has positive long-run variance
\(s^2=\sum_{h\in\Zz}\Cov(X_0,X_h)>0\). 
If $\psi(m)\le C_0\rho^m$ for some $0<\rho<1$, then, for all sufficiently large $n$,
\begin{equation}\label{eq:geometric-corollary}
 \dk(W_n,Z)
 \le
 \frac{C}{s^2\sqrt n}
 \left\{M_4+C_0d\frac{2-\rho}{(1-\rho)^2}\right\}^2.
\end{equation}

Alternatively, if  further $\psi(m)\le C_0(m+1)^{-a}$ with $a>2$, then, for all sufficiently large $n$,
\begin{equation}\label{eq:algebraic-corollary}
 \dk(W_n,Z)
 \le
 \frac{C}{s^2\sqrt n}
 \left[M_4+C_0d\{\zeta(a-1)+\zeta(a)\}\right]^2,
\end{equation}
where $\zeta$ denotes the Riemann zeta function.
\end{enumerate}
\end{corollary}

\section{Some Applications}\label{sec:applications}

In this section, we will give  three applications of our main results.  In these applications, our main theorem yields a  Berry--Esseen bound of order $n^{-1/2}$.

\subsection{A random-input implicit graph neural network on a path}\label{subsec:implicit-gnn}

Implicit graph neural networks represent node states by the solution of a fixed-point message-passing equation.  We consider the scalar equilibrium layer on the weighted two-sided path graph with vertex set $\Zz$.  For fixed  $0<\pi<1$ and \(i\in\Zz\), we define the normalized adjacency operator as follows:
\[
 (Wy)_i=\pi y_{i-1}+(1-\pi)y_{i+1}.
\]
Let $G:\R\to\R$ be a nonconstant globally Lipschitz activation with constant $L_G$; no bounded-range assumption is imposed.  Thus the setting includes, for example, the identity map, ReLU, leaky ReLU, softplus, and the usual Lipschitz versions of ELU.  Let $\{\varepsilon_i,i\in\Zz\}$ be independent, not necessarily identically distributed, random node inputs, and let $\{b_i,i\in\Zz\}$ be deterministic node offsets.  The equilibrium embedding and its centered version are defined, for $i\in\Zz$, by
\begin{equation}\label{eq:implicit-gnn-model}
 Y_i=G\!\left(b_i+\varepsilon_i+\lambda(WY)_i\right)
~\textrm{and}~
 X_i=Y_i-\E Y_i.
\end{equation}
For a length-$n$ node window, $n^{-1}\sum_{i=1}^nY_i$ is the scalar mean pooling of the equilibrium embeddings.

\medskip
Vinas and Amini \cite{VinasAmini2025} prove a qualitative central limit theorem in $1$-Wasserstein distance for finite-depth polynomial-GNN embeddings on growing community-based random graphs.  These results do not give a CLT or a finite-sample Kolmogorov Berry--Esseen bound for the pooled random-input implicit equilibrium in \eqref{eq:implicit-gnn-model}.The following theorem gives a Berry--Esseen bound for this model.

\begin{theorem}\label{thm:implicit-gnn}
Under \eqref{eq:implicit-gnn-model}, we suppose that  $b_*+M_{4,\varepsilon}<\infty$, where $b_*=\sup_i|b_i|$, $M_{4,\varepsilon}=\sup_{i\in \Zz}\|\varepsilon_{i}\|_{4}$. Let  $q=|\lambda|L_G<1$ and $B_G=|G(0)|+L_G(b_*+M_4)$. By  $L_4$-bounded equilibrium,  we mean a solution satisfying $\sup_i\|Y_i\|_4<\infty$. \eqref{eq:implicit-gnn-model} has a unique $L_4$-bounded equilibrium, the  centered field is geometrically $L_4(d)$-NED and satisfies $D_{4,n}\le B_{1}$, where $B_{1}=2L_GM_4\frac{1+2q-q^2}{(1-q)^3}$. If the covariance average $v_0$ in \eqref{eq:covariance-average} is positive, then, for all sufficiently large $n$, 
\begin{equation}\label{eq:implicit-gnn-rate}
 \dk(W_n,Z)
 \le
 \frac{CB_{1}^2}{v_0\sqrt n}.
\end{equation}

\end{theorem}

\begin{remark}\label{rem:implicit-gnn-literature}

Gu et al.\ \cite{GuEtAl2020}, Liu et al.\ \cite{LiuEtAl2022MGNNI},
and Baker et al.\ \cite{BakerEtAl2023} studied the formulation,
well-posedness, and computation of implicit GNNs, but do not consider
normal approximation. Vinas and Amini \cite{VinasAmini2025} proved a
central limit theorem for finite-depth polynomial GNNs on growing random
graphs, while Kojevnikov et al.\ \cite{KojevnikovMarmerSong2021}
established a central limit theorem for network-dependent variables;
neither gives a finite-sample Berry--Esseen bound for the implicit
equilibrium considered here. The bounds of Chen and Shao
\cite{ChenShao2004} and Janisch and Leh\'ericy
\cite{JanischLehericy2024} rely on  local-dependence or dependency-graph
assumptions, which require exact finite dependence neighborhoods.
In contrast, the present equilibrium has infinite-range but geometrically
decreasing dependence. Under $q<1$, our theorem gives the optimal
$n^{-1/2}$ Kolmogorov bound for mean pooling without bounded node states
or an exact finite dependence neighborhood.
\end{remark}

\subsection{Poisson-smoothed density of states for the one-dimensional Anderson model}\label{subsec:anderson}

Let $\kappa>0$ and let $\{\varepsilon_i,i\in\Zz\}$ be independent and identically distributed, nondegenerate real random variables with
\(M_4:=\|\varepsilon_0\|_4<\infty\). On $\ell^2(\Zz)$, consider the one-dimensional Anderson Hamiltonian for any $i\in\Zz$,
\begin{equation*}
 (H_\varepsilon u)_i
 =\kappa(u_{i-1}+u_{i+1})+\varepsilon_i u_i,
\end{equation*}
with its usual self-adjoint realization.  For any fixed $z=E+\mathrm i\eta$ with $E\in\R$ and $\eta>0$,  we let
\(R(z)=(H_\varepsilon-z)^{-1}\) and  \(R_{ij}(z)=\langle e_i,R(z)e_j\rangle\). Define $Y_i(z)=\Im R_{ii}(z)$ and $X_i(z)=Y_i(z)-\E Y_i(z)$, since
\[
 \frac1\pi Y_i(E+\mathrm i\eta)
 =\int_\R \frac1\pi\frac{\eta}{(x-E)^2+\eta^2}\,
   \langle e_i,\mathsf E_{H_\varepsilon}(\dd x)e_i\rangle,
\]
$Y_i$ is the Poisson-smoothed local density of states at site $i$.  Thus the spatial average $n^{-1}\sum_{i=1}^nY_i$ is a finite-window estimator of the smoothed density of states.

Let
\begin{equation}
 a_\eta=\log\!\left(1+\frac{\eta}{4\kappa}\right)~\textrm{and}~
 \rho_\eta=e^{-2a_\eta}
 =\left(1+\frac{\eta}{4\kappa}\right)^{-2}.\label{eq:anderson-ned}
\end{equation}

For the Dirichlet restriction $H_{\varepsilon,n}$ of $H_\varepsilon$ to
$\ell^2(\{1,\ldots,n\})$, define the centered finite-volume trace statistic
\begin{equation}\label{eq:anderson-finite-volume-statistic}
 \widetilde S_n(z)
 =\Im\operatorname{Tr}(H_{\varepsilon,n}-z)^{-1}
  -\E\Im\operatorname{Tr}(H_{\varepsilon,n}-z)^{-1}~\textrm{and}~
 \tau_n^2(z)=\Var\{\widetilde S_n(z)\}.
\end{equation}

Grinshpon and White \cite{GrinshponWhite2022} proved a central limit theorem for polynomial linear statistics of finite-volume Anderson Hamiltonians.  Dolai \cite{Dolai2024} extended the qualitative CLT to test functions in $C_P^1(\R)$; this class contains the Poisson kernel $x\mapsto\eta\{(x-E)^2+\eta^2\}^{-1}$ defining \eqref{eq:anderson-finite-volume-statistic}.  Hence asymptotic normality of this smoothed IDS statistic is covered by the existing CLT theory under its hypotheses, but those results do not provide a finite-sample Kolmogorov Berry--Esseen bound.

\begin{theorem}\label{thm:anderson-dos}
The field $\{X_i(z),i\geq1\}$ is strictly stationary, bounded in $L_4$, and geometrically $L_4(d)$-NED with \eqref{eq:anderson-ned}; moreover, $D_{4,n}\leq B_{2}$. If $v_{2}(z)>0$, then, for all sufficiently large $n$,
\begin{equation}\label{eq:anderson-infinite-volume-rate}
 \dk\!\left(\frac{S_n(z)}{\sigma_n(z)},Z\right)
 \le
 \frac{CB_{2}^2}
      {v_{2}(z)\sqrt n},
\end{equation}
and 
\begin{equation}\label{eq:anderson-finite-volume-rate}
 \dk\!\left(\frac{\widetilde S_n(z)}{\tau_n(z)},Z\right)
 \le
 \frac{C}{\sqrt n}
 \left\{
   \frac{B_{2}^2}{v_{2}(z)}
   +\frac{\kappa}{\eta^2\sqrt{v_{2}(z)}}
 \right\},
\end{equation}
 where $v_{2}(z) =\sum_{h\in\Zz}\Cov\{X_0(z),X_h(z)\}$ and $B_{2}
 =\frac{8M_4}{\eta^2}\frac{1+2\rho_\eta-\rho_\eta^2}{(1-\rho_\eta)^2}$.
\end{theorem}

\begin{remark}\label{rem:anderson-literature}
Reznikova \cite{Reznikova1981Schrodinger,Reznikova1981Jacobi},
Kirsch and Pastur \cite{KirschPastur2015}, Pastur and Shcherbina
\cite{PasturShcherbina2018}, and Grinshpon and White
\cite{GrinshponWhite2022} prove CLT for spectral counts or smooth and polynomial spectral statistics of random Schr\"odinger and Anderson operators, but do not give a finite-sample Berry--Esseen bound. Grinshpon \cite{Grinshpon2023} proves a mesoscopic CLT under exponential localization and a bounded single-site density. Our result gives the optimal $n^{-1/2}$ Kolmogorov
bound for this. It only requires a fourth moment and a positive covariance average.
\end{remark}

\subsection{Nonstationary lacunary sums generated by the doubling map}\label{subsec:dyadic}

Let $T:[0,1)\to[0,1)$ be the doubling map \(T(x)=2x-\lfloor2x\rfloor\).
Let $\{\varepsilon_j,j\in\Zz\}$ be independent Bernoulli random variables with
$\Pp(\varepsilon_j=0)=\Pp(\varepsilon_j=1)=1/2$, and define for  $i\in\Zz$,
\begin{equation}\label{eq:dyadic-state}
 V_i=\sum_{r=1}^\infty 2^{-r}\varepsilon_{i+r},
\end{equation}
Then $V_i$ is uniform on $[0,1)$ and $V_{i+1}=T(V_i)$ almost surely.  Hence, $(V_1,\ldots,V_n)$ has the same law as $(TU,T^2U,\ldots,T^nU)$ for a uniform random variable $U$ for every $n$.

Let $\{f_i:i\in\Zz\}$ be measurable real functions on $[0,1)$, extended one-periodically to $\R$, and let $X_i=f_i(V_i)-\int_0^1f_i(x)\dd x$. Assume
 \(M_{4,f}:=\sup_{i\in\Zz}\left(\int_0^1|f_i(x)|^4\dd x\right)^{1/4}<\infty.\)
For any  $0<t\le1$, define the $L_4$ modulus of continuity by:
\begin{equation*}
 \omega_{4,i}(t)
 =\sup_{|h|\le t}
  \left(\int_0^1|f_i(x+h)-f_i(x)|^4\dd x\right)^{1/4}
  ~\textrm{and}~
\omega_4(t)=\sup_{i\in\Zz}\omega_{4,i}(t).
\end{equation*}
Define the dyadic coordinate budget by 
\( B_{3} =\sum_{r=1}^\infty(r+1)\omega_4(2^{-r}).\) For any $m\ge0$, we define
\(\psi_{3}(m) =\sum_{r=m+1}^\infty\omega_4(2^{-r}).\)

\begin{theorem}\label{thm:dyadic-sums}
If $ B_{3}<\infty$, then $\{X_i,i\geq1\}$ is uniformly $L_4(d)$-NED with $\psi_{3}(m)$ and $D_{4,n}\le B_{3}$. If we further suppose  $v_{0}>0$, then for all sufficiently large $n$,
\begin{equation}\label{eq:dyadic-rate}
 \dk(W_n,Z)
 \le\frac{C B_{3}^2}
          {v_{0}\sqrt n}.
\end{equation}
If $\omega_4(t)\le Lt^\beta$ for some $\beta>0$ and $q=2^{-\beta}$, then
$B_{3} \le L\frac{q(2-q)}{(1-q)^2}$.
\end{theorem}

\begin{remark}\label{rem:dyadic-literature}
For the same lacunary statistic $\sum_{k=1}^nf_k(2^kU)$, H\"ormann \cite{Hormann2009} uses a single binary truncation depth and obtains, under a H\"older modulus, \(O\!\left((\log n)^{p-1}n^{1-p/2}\right)\), which becomes $O((\log n)^2/\sqrt n)$ at $p=3$; Ibragimov \cite{Ibragimov1967} obtains $O((\log n)^{1/2}/\sqrt n)$ in the same classical H\"older setting.  Optimal spectral Berry--Esseen theorems are available for expanding maps under uniformly bounded variation or H\"older norms \cite{Gouezel2005,DolgopyatHafouta2025,Leppanen2026}; the present result instead uses the weighted $L_4$ translation modulus $B_{3}$ and allows time-varying, potentially unbounded $L_4$ observables. Hence we have an optimal Berry-Esseen bound for this model.

\end{remark}

\section{Proofs of the main results }\label{sec:proofs}

\subsection{Some Lemmas and their proofs}\label{subsec:finite-product}\label{subsec:exact-coordinate-proof}
  The proofs of our main results rely on the normal Stein equation and a finite-product coordinate theorem. We firstly  introduce the necessary notation and establish the following preliminary lemmas.
For $z\in\R$, let $f_z$ denote the bounded solution of
\begin{equation*}
 f_z'(w)-wf_z(w)=\ind\{w\le z\}-\Phi(z).
\end{equation*}
The standard normal Stein solution satisfies
\begin{equation*}
 0\le f_z(w)\le1,~ |f_z'(w)|\le1,~|wf_z(w)|\le1
\end{equation*}
and $G_z(w):=wf_z(w)$ is nondecreasing; see Stein\cite{Stein1986} and Chen et al.\cite{ChenGoldsteinShao2011}. We will give the following lemma, whose  proof  can be found in Zhang \cite{Zhang2022}. 

\begin{lemma}\label{prop:stein-pair}
Let $(\mathcal X,\mathcal X',D,D^*)$ satisfy
\[
 (\mathcal X,\mathcal X',D,D^*)\stackrel d=
 (\mathcal X',\mathcal X,-D,D^*).
\]
Let $W=F(\mathcal X)$, $W'=F(\mathcal X')$, and $\Delta=W-W'$.  Assume
\[
 \E W=0,~ \E W^2=1,~ D,D\Delta,D^*\Delta\in L_1,
\]
and
\[
 \E(D\mid\mathcal X)=\lambda W,~ \lambda>0,~ D^*\ge|D|\quad\text{a.s.}
\]
Then
\begin{equation*}
 \dk(W,Z)
 \le
 \E\left|1-\frac{1}{2\lambda}\E(D\Delta\mid\mathcal X)\right|
 +\frac{2}{\lambda}\E\left|\E(D^*\Delta\mid\mathcal X)\right|.
\end{equation*}
\end{lemma}

The finite-dimensional input is the following exact-coordinate inequality. It does not require causality or stationarity.

\begin{lemma}\label{lem:exact-coordinate}
Let $3\le p\le4$, let $\{\varepsilon_j,j\in\Zz\}$ be independent random elements.  Let $X_1,\ldots,X_n\in L^p$ be centered and
$\cE$-measurable. If $D_{p,n}<\infty$ and $\sigma_{n}^{2}>0$, then
\begin{equation}
  \dk\!\left(\frac{S_n}{\sigma_n},Z\right)
  \le C_p\frac{n^{2/p}}{\sigma_n^2}D_{p,n}^2.\label{eq:lemma43-revised}
\end{equation}
\end{lemma}

Retain $S_n$, $\sigma_n$, and $W_n$ in Section~\ref{sec:main}. For $3\le p\le4$, let
\(M_{p,n}=\max_{1\le i\le n}\|X_i\|_p\), \(d_n^*=\max_{1\le i\le n}d_i\) and \(L_n=\sum_{i=1}^n d_i\). For $m\in\Nzero$, define
\(\Psi_1(m)=\sum_{r=0}^{m-1}(r+2)\psi(r)\), and \(A_{p,n}(m)=M_{p,n}+d_n^*\Psi_1(m)\), where $\Psi_1(0)=0$.

\begin{lemma}\label{lem:finite-scale}
For every $3\le p\le4$, $n\ge1$ with $\sigma_n^2>0$ and $m\in\Nzero$,
\begin{equation}\label{eq:finite-scale-bound}
 \dk(W_n,Z)
 \le C_p\left\{
 \frac{n^{2/p}}{\sigma_n^2}A_{p,n}^2(m)
 +1\wedge\left(\frac{L_n\psi(m)}{\sigma_n}\right)^{p/(p+1)}
 \right\}.
\end{equation}
Consequently,
\begin{equation}\label{eq:finite-scale-infimum}
 \dk(W_n,Z)
 \le C_p\inf_{m\in\Nzero}\left\{
 \frac{n^{2/p}}{\sigma_n^2}A_{p,n}^2(m)
 +1\wedge\left(\frac{L_n\psi(m)}{\sigma_n}\right)^{p/(p+1)}
 \right\}.
\end{equation}
\end{lemma}

Let $\eta_1,\ldots,\eta_N$ be independent random elements, and let $\eta_1',\ldots,\eta_N'$ be an independent copy. Let
\(\cG_j=\sigma(\eta_1,\ldots,\eta_j),\operatorname{~and~} \cG_0=\{\varnothing,\Omega\}\). For fixed  $3\le p\le4$ and let  $q=p/2\in[3/2,2]$ and $S=S(\eta_1,\ldots,\eta_N)\in L_p$ be  a centered functional, define
\(Y_j=\E(S\mid\cG_j)-\E(S\mid\cG_{j-1})\) and  \(S=\sum_{j=1}^NY_j\). $(i)$ denotes replacement of $\eta_i$ by $\eta_i'$. For $1\le i\le j\le N$, let
\[
 A_i=Y_i-Y_i^{(i)},~
 B_{j,i}=Y_j-Y_j^{(i)},~
 a_i=\|Y_i\|_p,~
 b_{j,i}=\|B_{j,i}\|_p.
\]
\begin{equation*}
 A_{N,p}=\left(\sum_{i=1}^Na_i^p\right)^{2/p},~
 B_{N,p}=\left\{\sum_{j=1}^N\left(\sum_{i<j}a_i b_{j,i}\right)^{p/2}\right\}^{2/p}~and~
 C_{N,p}=\left\{\sum_{i=1}^N\left(\sum_{j>i}a_j b_{j,i}\right)^{p/2}\right\}^{2/p}.
\end{equation*}

\begin{proposition}\label{prop:finite-product}
If $\sigma^2=\Var(S)>0$, then
\begin{equation}\label{eq:finite-product}
 \dk(S/\sigma,Z)
 \le
 \frac{C_p}{\sigma^2}
 \left( A_{N,p}+ B_{N,p}+ C_{N,p}\right).
\end{equation}
\end{proposition}

\begin{proof}[Proof of Lemma~\ref{lem:exact-coordinate}]
Firstly, we let \(J_{n,m}=\{-m,-m+1,\ldots,n+m\}\), \(\mathcal E_{n,m}=\sigma(\varepsilon_j:j\in J_{n,m})\), \(\widetilde {X}_{i,m}=\E(X_i\mid\mathcal E_{n,m})\), \(\widetilde{S}_{n,m}=\sum_{i=1}^n \widetilde{X}_{i,m}\) and 
\(\widetilde{\sigma}_{n,m}^2=\Var(\widetilde{S}_{n,m})\)  for fixed  integers $n\geq1$,  $m\ge1$ and $1\le i\le n$. Obviously, by Holder's inequality, we have that  $\E \widetilde{X}_{i,m}=0$ and  $\|\widetilde{X}_{i,m}\|_p\le\|X_i\|_p$.  Hence $\widetilde{S}_{n,m}$ is a centered
$L^p$-functional of the finite independent vector of \(\{\varepsilon_j:j\in J_{n,m}\}\).

Let \(\varepsilon^{\mathrm{out}}=(\varepsilon_k^{\mathrm{out}}:k\notin J_{n,m})\) be an independent copy of  the \(\{\varepsilon_k: k\notin J_{n,m}\}\).  Let  $\E_{\mathrm{out}}$ denote expectation only with respect to this outside vector; all coordinates with indices in $J_{n,m}$ are held fixed under
$\E_{\mathrm{out}}$. Let
$\varepsilon_{J_{n,m}}=(\varepsilon_j:j\in J_{n,m})$ be a common-kernel version of the conditional
expectation is
\(
  \widetilde{X}_{i,m}
  =\E_{\mathrm{out}}
    X_i(\varepsilon_{J_{n,m}},\varepsilon^{\mathrm{out}}).
\)
If $j\in J_{n,m}$, let $\varepsilon_{J_{n,m}}^{\{j\}}$ be obtained from
$\varepsilon_{J_{n,m}}$ by replacing only $\varepsilon_j$ by $\varepsilon_j'$.  Replacing the
$j$th coordinate in the measurable function defining $\widetilde{X}_{i,m}$ gives
\(
  \widetilde{X}_{i,m}^{\{j\}}
  =\E_{\mathrm{out}}
    X_i(\varepsilon_{J_{n,m}}^{\{j\}},\varepsilon^{\mathrm{out}}).
\)
Therefore, by conditional Jensen's inequality,
\begin{align}
 &\bigl\|\widetilde{X}_{i,m}-\widetilde{X}_{i,m}^{\{j\}}\bigr\|_p^p=
 \E\left|
   \E_{\mathrm{out}}
   \left[
     X_i(\varepsilon_{J_{n,m}},\varepsilon^{\mathrm{out}})
     -X_i(\varepsilon_{J_{n,m}}^{\{j\}},\varepsilon^{\mathrm{out}})
   \right]
 \right|^p \nonumber\\
 &\quad\le
 \E\E_{\mathrm{out}}
 \left|
     X_i(\varepsilon_{J_{n,m}},\varepsilon^{\mathrm{out}})
     -X_i(\varepsilon_{J_{n,m}}^{\{j\}},\varepsilon^{\mathrm{out}})
 \right|^p\quad=
 \bigl\|X_i-X_i^{\{j\}}\bigr\|_p^p.\label{4.7}
\end{align}
The last equality holds because the full vector
$(\varepsilon_{J_{n,m}},\varepsilon^{\mathrm{out}})$ has the same product law as
$(\varepsilon_k:k\in\Zz)$, and the pair obtained by replacing its $j$th coordinate has the
same joint law as the pair defining $(X_i,X_i^{\{j\}})$.  

If $j\notin J_{n,m}$, then $\widetilde{X}_{i,m}$ is 
$\mathcal{E}_{n,m}$-measurable and does not use the coordinate
$\varepsilon_j$, so $\widetilde{X}_{i,m}^{\{j\}}=X_{i,m}$. If $j\in J_{n,m}$, we define
\(
  \mathcal G_{j,m}=\sigma(\varepsilon_{-m},\ldots,\varepsilon_j)\), \(\mathcal G_{-m-1,m}=\{\varnothing,\Omega\}\),
\(Y_{j,m}=\E(\widetilde{S}_{n,m}\mid\mathcal G_{j,m})-\E(\widetilde{S}_{n,m}\mid\mathcal G_{j-1,m})\). Thus $Y_{j,m}$ is the $j$th Doob martingale difference.  Since $\widetilde{S}_{n,m}$ is centered and
$\mathcal G_{n+m,m}=\mathcal E_{n,m}$, we have \(
  \sum_{j=-m}^{n+m}Y_{j,m}=\E(\widetilde{S}_{n,m}\mid\mathcal G_{n+m,m})
    -\E(\widetilde{S}_{n,m}\mid\mathcal G_{-m-1,m})=\widetilde{S}_{n,m}-\E \widetilde{S}_{n,m}=\widetilde{S}_{n,m}\).

We next record the replacement representation of one Doob projection.  By 
\(\E(\widetilde{X}_{t,m}^{\{j\}}\mid\mathcal G_{j,m})=\E(\widetilde{X}_{t,m}\mid\mathcal G_{j-1,m})\), (\ref{4.7}), Minkowski's inequality and Jensen's inequality, we get 
\begin{align}
  &\|Y_{j,m}\|_p
  \le \sum_{t=1}^n
  \left\|
    \E(\widetilde{X}_{t,m}\mid\mathcal G_{j,m})
    -\E(\widetilde{X}_{t,m}\mid\mathcal G_{j-1,m})
  \right\|_p \le \sum_{t=1}^{n}\left\|\E(\widetilde{X}_{t,m}-\widetilde{X}_{t,m}^{\{j\}}\mid\mathcal G_{j,m})
 \right\|_p \nonumber\\ 
  &\le \sum_{t=1}^n\|\widetilde{X}_{t,m}-\widetilde{X}_{t,m}^{\{j\}}\|_p \le \sum_{t=1}^n\bigl\|X_t-X_t^{\{j\}}\bigr\|_p \le\sum_{t=1}^n\delta_{p,n}(j-t).\label{4.81}
\end{align}

Let $i,j\in J_{n,m}$ with $i<j$.  For distinct indices $i$ and $j$, the notation
$\widetilde{X}_{t,m}^{\{i,j\}}$ means that both coordinates are replaced by their independent copies.
Using the same coordinates after $j$ in the conditional-expectation kernels before and after
replacement of coordinate $i$. Using (\ref{4.81}), conditional Jensen's inequality, Doob projection and Minkowski's inequality,  we obtain  
\begin{align*}
  &~~~~\|Y_{j,m}-Y_{j,m}^{\{i\}}\|_p\\
 &=\Big\|\sum_{t=1}^{n}\left[
   \bigl\{\E(\widetilde{X}_{t,m}\mid\mathcal G_{j,m})-\E(\widetilde{X}_{t,m}\mid\mathcal G_{j-1,m})\bigr\}
   -\bigl\{\E(\widetilde{X}_{t,m}\mid\mathcal G_{j,m})-\E(\widetilde{X}_{t,m}\mid\mathcal G_{j-1,m})\bigr\}^{\{i\}}
 \right]\Big\|_p                                                                      \\
  &\leq\sum_{t=1}^{n}\Big\|\left[
   \bigl\{\E(\widetilde{X}_{t,m}\mid\mathcal G_{j,m})-\E(\widetilde{X}_{t,m}\mid\mathcal G_{j-1,m})\bigr\}
   -\bigl\{\E(\widetilde{X}_{t,m}\mid\mathcal G_{j,m})-\E(\widetilde{X}_{t,m}\mid\mathcal G_{j-1,m})\bigr\}^{\{i\}}
 \right]\Big\|_p                                                                      \\
 &\le\sum_{t=1}^n\bigl\|\widetilde{X}_{t,m}-\widetilde{X}_{t,m}^{\{i\}}-\widetilde{X}_{t,m}^{\{j\}}+\widetilde{X}_{t,m}^{\{i,j\}}\bigr\|_p=\sum_{t=1}^n\bigl\|(\widetilde{X}_{t,m}-\widetilde{X}_{t,m}^{\{i\}})-(\widetilde{X}_{t,m}^{\{j\}}-\widetilde{X}_{t,m}^{\{i,j\}})\bigr\|_p\\
 &\leq\sum_{t=1}^{n}\left[\bigl\|\widetilde{X}_{t,m}-\widetilde{X}_{t,m}^{\{i\}}\big\|_{p}+\bigl\|\widetilde{X}_{t,m}^{\{j\}}-\widetilde{X}_{t,m}^{\{i,j\}}\bigr\|_p\right]\le2\sum_{t=1}^n\min\!\left\{\|\widetilde{X}_{t,m}-\widetilde{X}_{t,m}^{\{i\}}\|_p,\|\widetilde{X}_{t,m}-\widetilde{X}_{t,m}^{\{j\}}\|_p\right\}\\ 
 &\le2\sum_{t=1}^n\min\!\left\{\delta_{p,n}(i-t),\delta_{p,n}(j-t)\right\}.
\end{align*}
For $r\ge1$, denote \(h_r=\sum_{s\in\Zz}\min\!\left\{\delta_{p,n}(s),\delta_{p,n}(s+r)\right\}\). If $r=j-i$, the change of variable $s=i-t$ shows that the finite sum in the preceding display is
bounded by $h_{j-i}$.  Therefore, for $i<j$,
\begin{equation}\label{eq:projection-profile-main}
  \|Y_{j,m}-Y_{j,m}^{\{i\}}\|_p\le 2h_{j-i}.
\end{equation}

 Since all terms are nonnegative, Tonelli's theorem and
the change of variable $t=s+r$ give \(\sum_{r\in\Zz}\sum_{s\in\Zz}
  \min\!\left\{\delta_{p,n}(s),\delta_{p,n}(s+r)\right\}=\sum_{s,t\in\Zz} \min\!\left\{\delta_{p,n}(s),\delta_{p,n}(t)\right\}\). Split the last double sum into the two disjoint regions $|t|\le|s|$ and $|s|<|t|$. On the first region, the minimum is at most $\delta_{p,n}(s)$; for fixed $s$, there are
$2|s|+1$ integers $t$ satisfying $|t|\le|s|$.  On the second region, the minimum is at most
$\delta_{p,n}(t)$; for fixed $t$, there are $(2|t|-1)_+$ integers $s$ satisfying $|s|<|t|$.
Consequently,
\begin{align}
  \sum_{r\ge1}h_r &=\sum_{r\ge1}\sum_{s\in\Zz}\min\!\left\{\delta_{p,n}(s),\delta_{p,n}(s+r)\right\}\nonumber\\
  &=\sum_{s,t\in\Zz,t> s}\min\{\delta_{p,n}(s),\delta_{p,n}(t)\}\leq \sum_{s,t\in\Zz}\min\{\delta_{p,n}(s),\delta_{p,n}(t)\}\nonumber\\
 &\le\sum_{s\in\Zz}(2|s|+1)\delta_{p,n}(s)+\sum_{t\in\Zz}\max\{2|t|-1,0\}\delta_{p,n}(t)\nonumber\\
 &\le 4\sum_{r\in\Zz}(1+|r|)\delta_{p,n}(r)=4D_{p,n}.\label{eq:q-total-bound}
\end{align}

For $j\in\mathcal{Z}$, we denote 
\(g_j=\sum_{t=1}^n\delta_{p,n}(j-t)\) and \(g=(g_j:j\in\mathbb Z)\).
 The sequence $g$ is the discrete
convolution of the sample indicator $\boldsymbol 1_{\{1,\ldots,n\}}$ with the sequence
$r\mapsto\delta_{p,n}(r)$.  By Lemma \ref{lem:app-young}, we have  \(\|g\|_{\ell_{p}}\le
  \|\boldsymbol 1_{\{1,\ldots,n\}}\|_{\ell_{p}}
  \sum_{r\in\Zz}\delta_{p,n}(r) \le n^{1/p}D_{p,n}\) and
 \(\|g\|_{\ell_{p/2}}\le\|\boldsymbol 1_{\{1,\ldots,n\}}\|_{\ell_{p/2}}
  \sum_{r\in\Zz}\delta_{p,n}(r)\le n^{2/p}D_{p,n}\), where we used  $\sum_r\delta_{p,n}(r)\le D_{p,n}$.

The retained coordinate set $J_{n,m}$ contains \(N=n+2m+1\) coordinates.  Relabel them increasingly when Proposition~\ref{prop:finite-product} is applied.  In the present indexing, for $i<j$, we let  \(a_{j,m}=\|Y_{j,m}\|_p\) and \(b_{j,i,m}=\|Y_{j,m}-Y_{j,m}^{\{i\}}\|_p\).  Extend $a_{j,m}$ by zero for $j\notin J_{n,m}$.  The estimates already proved are \(a_{j,m}\le g_j\) and \(b_{j,i,m}\le2h_{j-i}\).  

For  \(A_{N,p}\), using  $a_{j,m}\le g_j$ and the preceding $\ell^p$ estimate, we have 
\begin{align}
 A_{N,p}
  &\le\left(\sum_{j\in\Zz}g_j^p\right)^{2/p}
   =\|g\|_{\ell^p}^2  \le n^{2/p}D_{p,n}^2.\label{a4.9}
\end{align}

For \(B_{N,p}\), write an earlier coordinate as $i=j-r$ with $r\ge1$, then \(\sum_{\substack{i\in J_{n,m}\\i<j}}a_{i,m}b_{j,i,m}\le2\sum_{r\ge1}g_{j-r}h_r\). Thus $ B_{N,p}$ is bounded by the $\ell^{p/2}$ norm of a convolution.  Here $g_{\,\cdot-r}$ denotes the shifted sequence $j\mapsto g_{j-r}$.  By Minkowski's
inequality in $\ell^{p/2}$ and the translation invariance of this norm,
\begin{align}
  B_{N,p}
  &\le2\left\|\sum_{r\ge1}h_r g_{\,\cdot-r}\right\|_{\ell^{p/2}} \le2\sum_{r\ge1}h_r\|g_{\,\cdot-r}\|_{\ell^{p/2}} =2\|g\|_{\ell^{p/2}}\sum_{r\ge1}h_r\nonumber\\
  &\le2\bigl(n^{2/p}D_{p,n}\bigr)\bigl(4D_{p,n}\bigr)=8n^{2/p}D_{p,n}^2.\label{a4.10}
\end{align}

For \(C_{N,p}\), write a later projection as $j=i+r$ with $r\ge1$.  The same two
bounds give
\[
  \sum_{\substack{j\in J_{n,m}\\j>i}}a_{j,m}b_{j,i,m}
  \le2\sum_{r\ge1}g_{i+r}h_r.
\]
Here $g_{\,\cdot+r}$ denotes the shifted sequence $i\mapsto g_{i+r}$.  Reflection and translation preserve the $\ell^{p/2}$ norm.  Hence the same calculation yields
\begin{align}
C_{N,p}\le2\left\|\sum_{r\ge1}h_r g_{\,\cdot+r}\right\|_{\ell^{p/2}} \le2\|g\|_{\ell^{p/2}}\sum_{r\ge1}h_r \le8n^{2/p}D_{p,n}^2.\label{a4.11}
\end{align}
Combining  (\ref{a4.9})-(\ref{a4.11}) with  Proposition~ \ref{prop:finite-product}, we obtain, where $\widetilde{\sigma}_{n,m}^2>0$, 
\begin{align}
  \dk\!\left(\frac{\widetilde{S}_{n,m}}{\widetilde{\sigma}_{n,m}},Z\right)
  &\le
  \frac{C_p}{\widetilde{\sigma}_{n,m}^2}
  \bigl( A_{N,p}+ B_{N,p}+ C_{N,p}\bigr)\le C_p\frac{n^{2/p}}{\widetilde{\sigma}_{n,m}^2}D_{p,n}^2.\label{4.14}
\end{align}
The right-hand side does not contain $N=n+2m+1$; the estimate is therefore uniform in the size of the retained coordinate
window.

Since $\bigcup_{m\ge1}J_{n,m}=\Zz$, the sigma-fields $\mathcal E_{n,m}$ increase to
$\mathcal E=\sigma(\varepsilon_j:j\in\Zz)$.  Since every $X_i$ is $\mathcal E$-measurable and belongs to
$L^p$. The $L^p$ martingale convergence theorem gives  $\|\widetilde{X}_{i,m}-X_i\|_p\rightarrow0$ as $m\rightarrow\infty$ for each  $1\le i\le n$.
Because $n$ is fixed, Minkowski's inequality gives $\|\widetilde{S}_{n,m}-S_n\|_p
\le\sum_{i=1}^n\|\widetilde{X}_{i,m}-X_i\|_p\rightarrow0$, as $m\rightarrow\infty$.

Since $p\ge3>2$, convergence also holds in $L^2$.  Both sums are centered, so
$\widetilde{\sigma}_{n,m}=\|\widetilde{S}_{n,m}\|_2$ and $\sigma_n=\|S_n\|_2$.  
Since $\sigma_n>0$, we have $\widetilde{\sigma}_{n,m}\ge\sigma_n/2>0$ for all sufficiently large $m$.
For such $m$, adding and subtracting $S_n/\widetilde{\sigma}_{n,m}$ and using  reverse triangle inequality in $L^2$, we have 
\begin{align*}
 \left\|\frac{\widetilde{S}_{n,m}}{\widetilde{\sigma}_{n,m}}-\frac{S_n}{\sigma_n}\right\|_2
 &\le
 \frac{\|\widetilde{S}_{n,m}-S_n\|_2}{\widetilde{\sigma}_{n,m}}
 +\|S_n\|_2\left|\frac1{\widetilde{\sigma}_{n,m}}-\frac1{\sigma_n}\right|                  \\
 &\le
 \frac{2}{\sigma_n}\|\widetilde{S}_{n,m}-S_n\|_2
 +\frac{2}{\sigma_n}|\widetilde{\sigma}_{n,m}-\sigma_n|\\
 &\le
 \frac{2}{\sigma_n}\|\widetilde{S}_{n,m}-S_n\|_2
 +\frac{2}{\sigma_n}\|\widetilde{S}_{n,m}-S_n\|_2\rightarrow0.
\end{align*}
Thus
\(
 \widetilde{S}_{n,m}/\widetilde{\sigma}_{n,m}
  \rightarrow
  S_n/\sigma_n,
\) 
in $L^2$, as $m\rightarrow\infty$,  and hence in probability.

It remains to justify passage to the Kolmogorov distance.  Let \(V_m=\widetilde{S}_{n,m}/\widetilde{\sigma}_{n,m}\), \(V=S_n/\sigma_n\) and 
\(d_m=\dk(V_m,Z)\). Choose a subsequence $m_k$ such that $d_{m_k}\to\liminf_{m\to\infty}d_m$.  
Since $V_{m}\rightarrow V$ in probability. By Lemma \ref{lem:app-lower-semicontinuity} gives
\(\dk\!\left(S_n/\sigma_n,Z\right)\le
  \liminf_{m\to\infty}
  \dk\!\left(S_{n,m}/\widetilde{\sigma}_{n,m},Z\right)\).
Finally, combine this lower-semicontinuity inequality with $(\ref{4.14})$ and  $\widetilde{\sigma}_{n,m}^2\to\sigma_n^2$ to obtain
\[
  \dk\!\left(\frac{S_n}{\sigma_n},Z\right)
  \le
  C_p\frac{n^{2/p}}{\sigma_n^2}D_{p,n}^2.
\]
Hence, \eqref{eq:lemma43-revised} holds.
\end{proof}

\begin{proof}[Proof of Lemma~\ref{lem:finite-scale}]

For any fixed  $m\in\Nzero$, we denote 
\begin{equation*}
X_{i,m}=\E(X_i\mid\cF_{i,m}),~
 S_{n,m}=\sum_{i=1}^nX_{i,m},~
 \sigma_{n,m}^2=\Var(S_{n,m})~\operatorname{and}~
 R_{n,m}=S_n-S_{n,m}.
\end{equation*}

Let $X_{i,m}^{\{j\}}$ denote the variable obtained by replacing only $\varepsilon_j$ by an independent copy $\varepsilon'_j$, then we denote  \(\delta_{p,n}^{(m)}(r)=\max_{1\le i\le n}\bigl\|X_{i,m}-X_{i,m}^{\{i+r\}}\bigr\|_p\) and 
\(D_{p,n}^{(m)}=\sum_{r\in\Zz}(1+|r|)\delta_{p,n}^{(m)}(r)\). 
From central coordinate and Holder's inequality, we have 
\begin{align*}
 \delta_{p,n}^{(m)}(0)=\max_{1\leq i\leq n}\bigl\|X_{i,m}-X_{i,m}^{\{i\}}\bigr\|_p\le\max_{1\leq i\leq n}[ \|X_{i,m}\|_p+\bigl\|X_{i,m}^{\{i\}}\bigr\|_p]  =2\max_{1\leq i\leq n}\|X_{i,m}\|_p
 \le2M_{p,n}.
\end{align*}
Furthermore,  by the Definition \ref{def:ned}, 
$\cF_{i,|r|-1}\subset\cF_{i,m}$ when  $1\le |r|\le m$,then  we have 
\begin{align*}
\delta_{p,n}^{(m)}(r)&= \max_{1\leq i\leq n}\bigl\|X_{i,m}-X_{i,m}^{\{i+r\}}\bigr\|_p\nonumber\\
 &\le \max_{1\leq i\leq n}\|X_{i,m}-X_{i,|r|-1}\|_p
      +\max_{1\leq i\leq n}\bigl\|X_{i,m}^{\{i+r\}}-X_{i,|r|-1}\bigr\|_p \nonumber\\
&=2\max_{1\leq i\leq n}\|X_{i,m}-X_{i,|r|-1}\|_p=2\max_{1\leq i\leq n}\|\E(X_i\mid\cF_{i,m})
   -\E\{\E(X_i\mid\cF_{i,|r|-1})\mid\cF_{i,m}\}\|_p\\
&= 2\max_{1\leq i\leq n}\|\E\bigl\{X_i-X_{i,|r|-1}\mid\cF_{i,m}\bigr\}\|_p\le 2\max_{1\leq i\leq n}\|X_i-X_{i,|r|-1}\|_p\\
 &\le 2\max_{1\leq i\leq n}d_i\psi(|r|-1)\le2d_n^*\psi(|r|-1).
\end{align*}

If $|r|>m$, then $X_{i,m}$ is a measurable function only of
$\varepsilon_{i-m},\ldots,\varepsilon_{i+m}$, and hence
$X_{i,m}^{\{i+r\}}=X_{i,m}$, which implies \(\delta_{p,n}^{(m)}(r)=0\).   It follows that
\begin{align}
 D_{p,n}^{(m)}
 &=\delta_{p,n}^{(m)}(0)
   +\sum_{r=1}^{m}(r+1)
       \bigl\{\delta_{p,n}^{(m)}(r)+
              \delta_{p,n}^{(m)}(-r)\bigr\}\nonumber \\
 &\le2M_{p,n}
   +4d_n^*\sum_{r=1}^{m}(r+1)\psi(r-1)\nonumber \\
 &=2M_{p,n}
   +4d_n^*\sum_{s=0}^{m-1}(s+2)\psi(s) \nonumber \\
 &=2M_{p,n}+4d_n^*\Psi_1(m)\le4A_{p,n}(m).\label{4.6}
\end{align}

By Minkowski's inequality and the
NED assumption, the approximation reminder satisfies
\begin{align}\label{a4.7}
 \|R_{n,m}\|_p=\left\|\sum_{i=1}^n\{X_i-X_{i,m}\}\right\|_p \le\sum_{i=1}^n\|X_i-X_{i,m}\|_p
 \le\sum_{i=1}^n d_i\psi(m)
 =L_n\psi(m).
\end{align}
Since $p\ge3>2$, (\ref{a4.7}) also gives
$\|R_{n,m}\|_2\le\|R_{n,m}\|_p\le L_{n}\psi(m)$.  Both $S_n$ and $S_{n,m}$ are centered, and hence the reverse triangle inequality in $L_2$ yields
\begin{align*}
 |\sigma_{n,m}-\sigma_n|=\bigl|\|S_{n,m}\|_2-\|S_n\|_2\bigr|\le\|S_{n,m}-S_n\|_2=\|R_{n,m}\|_2\le L_n\psi(m),
\end{align*}
which implies that 
\( 1-\eta_m \le\sigma_{n,m}/\sigma_n\le1+\eta_m\). If $\eta_{m}\geq 1/2$, then $d_{K}(W_{n},Z)\leq 1$. Hence, we  only consider $0<\eta_{m}<1/2$, which implies
\(1/2\le\sigma_{n,m}/\sigma_n\le3/2\)
and $\sigma_{n,m}>0$, where  $\eta_{m}=L_{n}\psi(m)/{\sigma_{n}}$.  Let \(V_{n,m}=S_{n,m}/\sigma_{n,m}\) and \(r_m=\sigma_{n,m}/\sigma_n\). 

We next compare $W_n$ with $V_{n,m}$.  For any  $x\in\R$ and $t>0$, we have 
\(\{S_n\le\sigma_nx,\ |R_{n,m}|\le t\sigma_n\}\subset
 \{S_{n,m}\le\sigma_n(x+t)\}\), which implies that \(\Pp(W_n\le x)\le \Pp\left(V_{n,m}\le(x+t)/r_m\right)
      +\Pp(|R_{n,m}|>t\sigma_n)\). Hence, by Markov's inequality and (\ref{a4.7}), we have 
\begin{align*}
 & \Pp(W_n\le x)-\Phi(x)\\
 &\le\Pp\left(V_{n,m}\le\frac{x+t}{r_m}\right)+\Pp(|R_{n,m}|>t\sigma_n)-\Phi(x)\\
 &= \Pp\left(V_{n,m}\le\frac{x+t}{r_m}\right)-\Phi\left(\frac{x+t}{r_m}\right)+\Pp(|R_{n,m}|>t\sigma_n)+\Phi\left(\frac{x+t}{r_m}\right)-\Phi(x)\\
 &\leq \dk(V_{n,m},Z)+\left|\Phi\left(\frac{x+t}{r_m}\right)-\Phi(x)\right|+\frac{\E|R_{n,m}|^p}{t^p\sigma_n^{p}}\\
 &\le\dk(V_{n,m},Z)+\left|\Phi\left(\frac{x+t}{r_m}\right)-\Phi(x)\right|+\eta_m^p t^{-p}.
 \end{align*}
 Similarly  \(\{S_{n,m}\le\sigma_n(x-t),\ |R_{n,m}|\le t\sigma_n\}\subset\{S_n\le\sigma_nx\}\) implies that \(
 \Pp(W_n\le x)\ge \Pp\left(V_{n,m}\le\frac{x-t}{r_m}\right)-\Pp(|R_{n,m}|>t\sigma_n)\), then we have 
 \begin{align*}
 \Phi(x)-\Pp(W_n\le x)
 &\le\dk(V_{n,m},\mathbb{Z})+
 \left|\Phi\left(\frac{x-t}{r_m}\right)-\Phi(x)\right|
 +\eta_m^p t^{-p}.
\end{align*}

By $r_m\in[1/2,3/2]$ and the standard normal density
$\phi$ is bounded, for fixed $x$, let $\Phi(x/s)$ on $[1/2,3/2]$.  Then
\(
 |\frac{d}{ds}\Phi(x/s)|
 =|x|/s^2\phi(x/s)
 =|x/s|\cdot1/s\cdot\phi(x/s)
 \le2\sup_{y\in\R}|y|\phi(y),
\)
which combining with  mean-value theorem and the variance comparison above consequently, one can get that  
\begin{align*}
 \left|\Phi\left(\frac{x\pm t}{r_m}\right)-\Phi(x)\right|
 &\le
 \left|\Phi\left(\frac{x\pm t}{r_m}\right)
       -\Phi\left(\frac{x}{r_m}\right)\right|
 +\left|\Phi\left(\frac{x}{r_m}\right)-\Phi(x)\right| \nonumber\\
 &\le \frac{t}{r_m\sqrt{2\pi}}
 +\left|\Phi\left(\frac{x}{r_m}\right)-\Phi(x)\right|\nonumber\\
&\leq \frac{t}{r_m\sqrt{2\pi}}+ C|r_m-1|
 \leq \frac{t}{r_m\sqrt{2\pi}}+ C\eta_m.
\end{align*}

For simplicity, we denote $\alpha_{p}=p/(p+1)$, taking $t=\eta_m^{\alpha_p}$.  Since
$\alpha_p=p/(p+1)<1$, we have  \(\eta_m^pt^{-p}=\eta_m^{\,p-p^2/(p+1)}=\eta_m^{p/(p+1)}\geq \eta_m\). Thus  
\[
 \dk(W_n,Z)
 \le \dk(V_{n,m},Z)+C_p\eta_m^{p/(p+1)}.
\]

 When  $\eta_m\ge1/2$, then we have 
\(1\wedge\eta_m^{\alpha_p}\ge \left(1/2\right)^{\alpha_p}=2^{-\alpha_p}.\)
Consequently,
\(d_{\mathrm K}(W_n,Z)\le 1\le 2^{\alpha_p}\bigl(1\wedge\eta_m^{\alpha_p}\bigr)\), then  \eqref{eq:finite-scale-bound} is therefore immediate in this case. 
Hence, combining the last four displays and taking the supremum over $x$ yields, for every $t>0$,
\[
 \dk(W_n,Z)
 \le \dk(V_{n,m},Z)+C\{t+\eta_m^pt^{-p}+\eta_m\}.
\]

When $\eta_m=0$, then we have that $d_{K}(W_{n},Z)=d_{K}(V_{n,m},Z)$.

It remains to estimate the localized normal approximation in this case.
Lemma~\ref{lem:exact-coordinate}, applied to the centered variables
$X_{1,m},\ldots,X_{n,m}$, gives
$\dk(V_{n,m},Z)\le C_p n^{2/p}\bigl(D_{p,n}^{(m)}\bigr)^2/\sigma_{n,m}^2$.  Using $\sigma_{n,m}\ge\sigma_n/2$ and
$(\ref{4.6})$, we obtain 
\begin{align*}
 \dk(V_{n,m},Z)\le C_p\frac{n^{2/p}}{\sigma_{n,m}^2}
          \bigl(D_{p,n}^{(m)}\bigr)^2\le C_p\frac{n^{2/p}}{(\sigma_n/2)^2}
          [4A_{p,n}(m)]^2\le C_p\frac{n^{2/p}}{\sigma_n^2}A_{p,n}^2(m),
\end{align*}
Since $\eta_m<1/2$ implies
$\eta_m^{p/(p+1)}=1\wedge\eta_m^{p/(p+1)}$, substitution into the preceding
smoothing bound proves \eqref{eq:finite-scale-bound} in the present case.
The case $\eta_m\ge1/2$ was already settled by the trivial estimate
$\dk(W_n,Z)\le1$.  Thus \eqref{eq:finite-scale-bound} holds for every
$m\in\Nzero$.  Taking the infimum over $m$ gives
\eqref{eq:finite-scale-infimum}.
\end{proof}

For convenience in proving Lemma 4.4, we denote
\(v_n=\frac1n\sum_{i=1}^n\sum_{k\in\Zz}\Cov(X_i,X_{i+k}).\)

\begin{lemma}\label{lem:covariance-average}
Let  $\{X_{i}, i\in \Zz\}$ is a centered $L_{p}$-NED sequence on the independent random variables $\{\epsilon_{j},j\in \Zz\}$ for some $p\geq2$.  Assume  that  $\sup_i\|X_i\|_2<\infty$, $d<\infty$, and $\sum_{m\ge0}\psi(m)<\infty$. Then
\begin{equation}\label{eq:variance-average-limit}
 \frac{\sigma_n^2}{n}-v_n\longrightarrow0.
\end{equation}
Consequently, if $v_0=\liminf_n v_n>0$, then $\sigma_n^2\ge v_0n/2$ for all sufficiently large $n$.
\end{lemma}

\begin{proof}
For any  $h\ge1$, set
\(q_h=\left\lfloor(h-1)/2\right\rfloor\) and  \(X_{i,q_h}=\E(X_i\mid\cF_{i,q_h})\). Since $2q_h<h$, the $\sigma$-fields $\cF_{i,q_h}$ and $\cF_{i+h,q_h}$ are generated by  disjoint sets of independent coordinates, which implies that the centered local variables are independent. Therefore by Cauchy-Schwarz inequality, 
\begin{align*}
 |\Cov(X_i,X_{i+h})|
 &\le\|X_i-X_{i,q_h}\|_2\|X_{i+h}\|_2
 +\|X_{i,q_h}\|_2\|X_{i+h}-X_{i+h,q_h}\|_2\notag\\
 &\le M_2(d_i+d_{i+h})\psi(q_h)
 \le2M_2d\psi(q_h).
 \label{eq:covariance-envelope-main}
\end{align*}
The same bound holds for $h\leq-1$, thus 
\(\sum_{k=1}^{\infty}|Cov(X_{i},X_{i+k})|\leq4M_2d\sum_{q\ge0}\psi(q)<\infty\).
 
Letting  $j=i+k$,  we have that 
\(
 nv_n=\sum_{i=1}^n\sum_{j\in\Zz}\Cov(X_i,X_j)\) and 
 \( \sigma_n^2=\sum_{i=1}^n\sum_{j=1}^n\Cov(X_i,X_j)\), then 
\begin{align*}
|nv_n-\sigma_n^2|&=\sum_{h=1}^{\infty}\sum_{1\leq i\leq n,i+h>n}
\operatorname{Cov}(X_{i},X_{i+h})+ \sum_{h=1}^{\infty}\sum_{1\leq i\leq n,i-h\leq 0}\operatorname{Cov}(X_{i},X_{i-h})\\
&\le4M_{2}d\sum_{h=1}^{\infty}(h\wedge n)\psi(q_h),  
\end{align*}
which implies that  \eqref{eq:variance-average-limit} holds. If $v_0>0$, then eventually $v_n\ge3v_0/4$ and $|\sigma_n^2/n-v_n|\le v_0/4$, which gives $\sigma_n^2\ge v_0n/2$.
\end{proof}

\subsection{Proof of Theorem~\ref{thm:p-moment} }\label{subsec:main-theorem-proof}

\begin{proof}[Proof of Theorem \ref{thm:p-moment}]
Since  $v_{0}>0$, there exists 
$n_1$ such that
\( v_n\ge 3v_0/4\) for $n\geq n_{1}$. On the other hand, the convergence in Lemma~\ref{lem:covariance-average} yields an integer $n_2$
such that for  $n\geq n_{2}$, we have 
\(
 \left|\sigma_n^2/n-v_n\right|\le v_0/4.
\)
Consequently, for $n\ge n_0:=n_1\vee n_2$,
\begin{align*}
 \frac{\sigma_n^2}{n}\ge v_n-\left|\frac{\sigma_n^2}{n}-v_n\right|\ge \frac{3v_0}{4}-\frac{v_0}{4}=\frac{v_0}{2},
\end{align*}
so that
\(\sigma_n^2\ge \frac{v_0}{2}n>0.\) 

Obviously, the variables
$X_1,\ldots,X_n$ are centered, belong to $L_p$, are measurable with
respect to $\sigma(\varepsilon_j:j\in\Zz)$. Hence the assumption $D_{p,n}<\infty$ permits the direct use of
Lemma~\ref{lem:exact-coordinate} and gives
\(
 \dk(W_n,Z)
 \le C_pn^{2/p}D_{p,n}^{\,2}/\sigma_n^2.
\)
Substituting the
preceding lower bound for $\sigma_n^2$, we obtain, for $n\ge n_0$,
\begin{align*}
 \dk(W_n,Z)\le C_p\frac{n^{2/p}}{\sigma_n^2}D_{p,n}^{\,2}\le C_p\frac{n^{2/p}}{(v_0/2)n}D_{p,n}^{\,2}
 =\frac{C_pD_{p,n}^{\,2}}{v_0n^{1-2/p}},
\end{align*}
which implies  (\ref{eq:p-main-rate}).

By Minkowski's inequality, we have \(
 \delta_{p,n}(0)=\max_{1\le i\le n}\|X_i-X_i^{\{i\}}\|_p \le\max_{1\le i\le n}
\bigl(\|X_i\|_p+\|X_i^{\{i\}}\|_p\bigr)=2\max_{1\le i\le n}\|X_i\|_p\le 2M_p\). 

The coordinate $\varepsilon_{i+r}$ does not belong to
the window generating $\cF_{i,|r|-1}$.  Hence replacement of
$\varepsilon_{i+r}$ leaves the measurable function $X_{i,|r|-1}$ unchanged.
Thus, we have that 
\[
 (X_i^{\{i+r\}},X_{i,|r|-1})\ \stackrel{d}{=}\ (X_i,X_{i,|r|-1}).
\]
Consequently, the triangle inequality, replacement invariance, and the
$L_p(d)$-NED condition give
\begin{align*}
 \|X_i-X_i^{\{i+r\}}\|_p
 &\le \|X_i-X_{i,|r|-1}\|_p
       +\|X_i^{\{i+r\}}-X_{i,|r|-1}\|_p                                \\
 &=2\|X_i-X_{i,|r|-1}\|_p\le 2d_i\psi(|r|-1)
 \le 2d\psi(|r|-1).
\end{align*}
Taking the maximum over $1\le i\le n$ yields for any $r\ne0$, we have
\( \delta_{p,n}(r)\le2d\psi(|r|-1).\) 
Using the symmetry of the deterministic upper bound in $r$ and then
changing variables $l=r-1$, one can see that 
\begin{align*}
 D_{p,n}
 &=\delta_{p,n}(0)
   +\sum_{r=1}^{\infty}(r+1)\delta_{p,n}(r)
   +\sum_{r=1}^{\infty}(r+1)\delta_{p,n}(-r)                         \\
 &\le 2M_p
   +2d\sum_{r=1}^{\infty}(r+1)\psi(r-1)
   +2d\sum_{r=1}^{\infty}(r+1)\psi(r-1)                            \\
 &=2M_p+4d\sum_{r=1}^{\infty}(r+1)\psi(r-1)                        \\
 &=2M_p+4d\sum_{l=0}^{\infty}(l+2)\psi(l)=2M_p+4d\Psi_1,
\end{align*}
implies (\ref{eq:p-ned-budget}) holds, which combining with   (\ref{eq:p-main-rate}), we have (\ref{eq:p-ned-rate}).
\end{proof}

\subsection{Proof of three applications}\label{subsec:proof-ignn}\label{subsec:proof-anderson}\label{subsec:proof-dyadic}
\begin{proof}[Proof of Theorem \ref{thm:implicit-gnn}]
Let \(\|y\|_{4}:=\sup_{i\in\Zz}\|y_i\|_4\) and 
 \(\ell^\infty(L_4):=\{y=(y_i)_{i\in\Zz}:\|y\|_{4}<\infty\}\). 
By Lemma~\ref{lem:ignn-banach}, $(\ell^\infty(L_4),\|\cdot\|_{4})$ is a Banach space. Define 
\((T_\varepsilon y)_i
 :=G\bigl(b_i+\varepsilon_i+\lambda\{\pi y_{i-1}+(1-\pi)y_{i+1}\}\bigr)\). By the Lipschitz property of $G$, Minkowski's inequality, for every $y,z\in\ell^\infty(L_4)$, we get 
\begin{align*}
 \|(T_\varepsilon y)_i\|_4
 &\le |G(0)|+L_G|b_i|+L_G\|\varepsilon_i\|_4
       +|\lambda|L_G\|\pi y_{i-1}+(1-\pi)y_{i+1}\|_4  \\
 &\le B_G+q\{\pi\|y_{i-1}\|_4+(1-\pi)\|y_{i+1}\|_4\}
 \le B_G+q\|y\|_{4}
 \end{align*}
 and 
 \begin{align*}
 \|(T_\varepsilon y)_i-(T_\varepsilon z)_i\|_4
 &\le q\{\pi\|y_{i-1}-z_{i-1}\|_4+(1-\pi)\|y_{i+1}-z_{i+1}\|_4\}
 \le q\|y-z\|_{4}.
\end{align*}

The Banach fixed-point theorem can  give a unique fixed point
$Y=\{Y_i,i\in\Zz\}\in\mathbb\ell^\infty(L_4)$. Let $Y^{(0)}=0$ and $Y^{\{r+1\}}=T_\varepsilon Y^{\{r\}}$.  Then for any $r\ge0$,
\(\|Y^{\{r+1\}}-Y^{\{r\}}\|_{4}\le B_Gq^r\). Hence  for $s>r$,
\[
 \|Y^{\{s\}}-Y^{\{r\}}\|_{4}\leq \sum_{l=r}^{s-1}\|Y^{\{l+1\}}-Y^{\{l\}}\|_{4}
 \le B_G\sum_{l=r}^{s-1}q^l
 \le \frac{B_G}{1-q}q^r.
\]
Taking $s\rightarrow\infty$ for each fixed $r\geq0$ and then taking  $r=0$ for the second inequality, we obtain 
\begin{equation}
 \|Y-Y^{\{r\}}\|_{4}
 \le \frac{B_G}{1-q}q^r~\textrm{and}~
 \sup_{i\in\Zz}\|Y_i\|_4\le \frac{B_G}{1-q}.
\label{eq:ignn-picard-main}
\end{equation}
By Lemma~\ref{lem:ignn-finite-propagation}, we have  that $Y_i^{\{m+1\}}$ is $\cF_{i,m}$-measurable. Hence \eqref{eq:ignn-picard-main} gives 
\begin{align}
&\|X_i-\E(X_i\mid\cF_{i,m})\|_4=\|Y_i-\E(Y_i\mid\cF_{i,m})\|_4\nonumber\\
 &\le \|Y_i-Y_i^{\{m+1\}}\|_4+\|\E(Y_i-Y_i^{(m+1)}\mid\cF_{i,m})\|_4\nonumber\\
 &\le 2\|Y_i-Y_i^{\{m+1\}}\|_4\leq 2\|Y-Y^{\{m+1\}}\|_4
 \le \frac{2B_G}{1-q}q^{m+1}.
\label{eq:ignn-ned-main}
\end{align}

Thus the centered field is uniformly geometrically $L_4(d)$-NED with 
$d_i=2B_G/(1-q)$ and $\psi(m)=q^{m+1}$.


We next estimate the effect of replacing one input.  For any fixed  $j\in\Zz$, let
$Y^{\{j\}}$ be the fixed point obtained after replacing $\varepsilon_j$ by an independent copy,
and let
\(d_i^{(j)}:=\|Y_i-Y_i^{\{j\}}\|_4\).
Using $\|\varepsilon_j-\varepsilon'_j\|_4\le2M_4$, let $e_j$ be the unit mass at $j$ and  $W$ denote the path operator from Section~\ref{subsec:implicit-gnn}, then we have 
\begin{align*}
d_i^{\{j\}} &=\|Y_{i}-Y_{i}^{\{j\}}\|_{4}\nonumber\\
&=\|G\bigl(b_i+\varepsilon_i+\lambda\{\pi Y_{i-1}+(1-\pi)Y_{i+1}\}\bigr)-G\bigl(b_i+\varepsilon_i^{\{j\}}+\lambda\{\pi Y_{i-1}^{\{j\}}+(1-\pi)Y_{i+1}^{\{j\}}\}\bigr)\|_{4}\nonumber\\
&\leq L_{G}\left\|\left(\varepsilon_i-\varepsilon_i^{\{j\}}\right)+ \lambda\pi(Y_{i-1}-Y_{i-1}^{\{j\}})+\lambda(1-\pi)(Y_{i+1}-Y_{i+1}^{\{j\}})\right\|_{4}\nonumber\\
&\leq L_{G}\left\|\varepsilon_i-\varepsilon_i^{\{j\}}\right\|_{4}+ |\lambda|L_{G}\pi\left\|Y_{i-1}-Y_{i-1}^{\{j\}}\right\|_{4}+|\lambda|L_{G}(1-\pi)\left\|Y_{i+1}-Y_{i+1}^{\{j\}}\right\|_{4}\nonumber\\
&\leq L_{G}\left\|\varepsilon_i-\varepsilon_i^{\{j\}}\right\|_{4}+ |\lambda|L_{G}\left[\pi d_{i-1}^{\{j\}}+(1-\pi)d_{i+1}^{\{j\}}\right]\nonumber\\
&\leq 2L_{G}M_{4,\varepsilon}I(i=j)+q\left[\pi d_{i-1}^{\{j\}}+(1-\pi)d_{i+1}^{\{j\}}\right]
=2L_{G}M_{4,\varepsilon}e_{j}+qWd^{\{j\}}.
\end{align*}

 Iterating the componentwise inequality  $N+1$ times gives, and $W$ is an
$\ell^\infty$ contraction
\begin{align}
 d^{\{j\}}&\leq 2L_{G}M_{4,\varepsilon}e_{j}+qWd^{\{j\}}\nonumber\\
 &\leq 2L_{G}M_{4,\varepsilon}e_{j}+qW\left( 2L_{G}M_{4,\varepsilon}e_{j}+qWd^{\{j\}}\right)\nonumber\\
 &\leq\cdots\nonumber\\
 &\le 2L_G M_{4,\varepsilon}\sum_{\ell=0}^{N}q^\ell W^\ell e_j
      +q^{N+1}W^{N+1}d^{\{j\}},
 \label{eq:ignn-green-main}
\end{align}
We have $\|d^{\{j\}}\|_{\ell^\infty}=\sup_{i}\|Y_{i}-Y_{i}^{\{j\}}\|_{4}\leq\sup_{i}\|Y_{i}\|_{4}
+\|Y_{i}^{\{j\}}\|_{4}\leq2B_{G}/(1-q)$. Since $W$ is a contraction on $\ell^{\infty}$,  $\|q^{N+1}W^{N+1}d^{\{j\}}\|_{\ell^{\infty}}\leq q^{N+1}\|d^{\{j\}}\|_{\ell^{\infty}}\rightarrow0$, letting $N\rightarrow\infty$ in (\ref{eq:ignn-green-main}), we can get 
 \begin{align*}
 d^{\{j\}}_{i}\leq 2L_GM_{4,\varepsilon}\sum_{\ell=0}^{\infty}q^\ell \left(W^\ell e_j\right)_{i}=2L_GM_{4,\varepsilon}\sum_{\ell=0}^{\infty}q^\ell \left(W^\ell\right)_{ij},
\end{align*}
where  $(W^\ell)_{ij}=0$ for $\ell<|i-j|$ and
$0\le(W^\ell)_{ij}\le1$.  
By \eqref{eq:ignn-picard-main}, we have $\|d^{\{j\}}\|_{\ell^\infty}=\sup_{i\in \mathbb{Z}}d_{i}^{(j)}\leq\sup_{i\in \mathbb{Z}}[\|Y_{i}\|_{4}+\|Y_{i}^{\{j\}}\|_{4}]\le2B_G/(1-q)$. Therefore
\begin{equation}
 \|X_i-X_i^{\{j\}}\|_4= \|Y_i-Y_i^{\{j\}}\|_4
 =d_i^{\{j\}}
 \le \frac{2L_GM_{4,\varepsilon}}{1-q}q^{|i-j|}.
\label{eq:ignn-coordinate-profile-main}
\end{equation}

Taking $j=i+r$ in \eqref{eq:ignn-coordinate-profile-main} and summing the positive and negative displacements,
\begin{align}
 D_{4,n} &\le \frac{2L_GM_{4,\varepsilon}}{1-q}
       \sum_{r\in\Zz}(1+|r|)q^{|r|}\nonumber\\
 &=\frac{2L_GM_{4,\varepsilon}}{1-q}
   \left\{1+2\sum_{r=1}^{\infty}(r+1)q^r\right\} \nonumber\\
 &=\frac{2L_GM_{4,\varepsilon}}{1-q}
   \left\{1+2\left(\frac{q}{(1-q)^2}+\frac{q}{1-q}\right)\right\} \nonumber\\
 &=2L_GM_{4,\varepsilon}\frac{1+2q-q^2}{(1-q)^3}=B_{1}.
\label{eq:ignn-budget-main}
\end{align}
 Lemma~\ref{lem:coordinate-covariance} and \eqref{eq:ignn-coordinate-profile-main} imply that for any $h\ge0$,
\begin{align*}
 |\Cov(X_i,X_{i+h})|&\le\sum_{j\in\mathbb{Z}}\|X_{i}-X_{i}^{\{j\}}\|_{2}\|X_{i+h}-X_{i+h}^{\{j\}}\|_{2}\nonumber\\
 &\le\sum_{j\in\mathbb{Z}}\|X_{i}-X_{i}^{\{j\}}\|_{4}\|X_{i+h}-X_{i+h}^{\{j\}}\|_{4}\nonumber\\
 &\leq\left(\frac{2L_G M_{4,\varepsilon}}{1-q}\right)^2 \sum_{j\in \Zz}q^{|i-j|+|i+h-j|}\nonumber\\
&\leq\left(\frac{2L_G M_{4,\varepsilon}}{1-q}\right)^2 q^{h}\left(1+h+\frac{2q^{2}}{1-q^{2}}\right),
\label{eq:ignn-covariance-main}
\end{align*}
which implies 
$\sup_i\sum_h(1+|h|)|\Cov(X_i,X_{i+h})|<\infty$, combining with \eqref{eq:ignn-ned-main} and~\eqref{eq:ignn-budget-main}, together with $v_0>0$, by  Theorem~\ref{thm:p-moment}.  Thus, for all sufficiently large $n$,
\[
 \dk(W_n,Z)
 \le \frac{C D_{4,n}^2}{v_0\sqrt n}
 \le \frac{CB_{1}^2}{v_0\sqrt n},
\]
This completes the proof.
\end{proof}

\begin{proof}[Proof of Theorem \ref{thm:anderson-dos}]
Let $\operatorname{Spec}(H_\varepsilon)$ denote  the spectrum of $H_\varepsilon$.
Since $H_\varepsilon$ is self-adjoint,
\(\operatorname{Spec}(H_\varepsilon)\subset\mathbb R.\)
For $z=E+\mathrm{i}\eta$ with $\eta>0$, every
$\lambda\in\operatorname{Spec}(H_\varepsilon)$ satisfies
\(|z-\lambda|=\sqrt{(E-\lambda)^2+\eta^2}\geq \eta.\) Consequently,
\(
  \operatorname{dist}\bigl(
    z,\operatorname{Spec}(H_\varepsilon)
  \bigr)\geq\eta.
\)
In particular, $z$ belongs to the resolvent set of $H_\varepsilon$. The
resolvent norm formula gives self-adjoint operators. By  Cauchy–Schwarz inequality 
\[
  \|R(z)\|
  =
  \bigl\|(H_\varepsilon-z)^{-1}\bigr\|
  =
  \frac{1}{
    \operatorname{dist}\bigl(
      z,\operatorname{Spec}(H_\varepsilon)
    \bigr)}
  \leq \frac{1}{\eta}.
\]
 
\begin{align}
 |R_{ii}(z)|=\left|\langle  e_{i},R(z)e_{i}\rangle\right|\leq\|e_{i}\|\|R(z)e_{i}\|\leq\|R(z)\|\le\frac{1}{\eta}\nonumber
 \end{align}
and \begin{align}
 0\le \Im R_{ii}(z)=\int_{\mathbb{R}}\frac{\eta}{(x-E)^{2}+\eta^{2}} \langle e_i,\mathsf E_{H_\varepsilon}(\dd x)e_i\rangle\le\frac{1}{\eta},
\label{eq:anderson-resolvent-main} 
\end{align}
implies  $\|Y_i(z)\|_4\le1/\eta$ and $\|X_i(z)\|_4\le \|Y_i(z)\|_{4}+\E\|Y_i(z)\|_{4}\leq2/\eta$.  

By Lemmas \ref{lemma A.10} and \ref{A.11}, we have 
\begin{equation}
 |R_{ij}(z)|\le \frac{2}{\eta}e^{-a_\eta|i-j|}
\label{eq:anderson-ct-main}
\end{equation}
and 
\begin{align}\label{4.24}
  R_{ii}(z)-R_{ii}^{\{j\}}(z)
 = (\varepsilon'_j-\varepsilon_j) R_{ij}(z)R_{ji}^{\{j\}}(z).  
\end{align}
 Using $\|\varepsilon'_j-\varepsilon_j\|_4\le2M_4$, \eqref{eq:anderson-ct-main} and (\ref{4.24}), 
\begin{align}
 &\left\|X_i(z)-X_i^{\{j\}}(z)\right\|_4
 =\left\|\Im\left(R_{ii}(z)-R_{ii}^{\{j\}}(z)\right)\right\|_{4}\nonumber\\
 &\le\left\|R_{ii}(z)-R_{ii}^{\{j\}}(z)\right\|_{4}
=\left\|(\varepsilon'_j-\varepsilon_j)R_{ij}(z)R_{ji}^{\{j\}}(z)\right\|_{4}\nonumber\\
&\leq\left\|\varepsilon'_j-\varepsilon_j\right\|_{4}\sup_{Z}\|R_{ij}(z)\|_{\infty}\sup_{Z}\|R_{ji}^{\{j\}}(z)\|_{\infty}\nonumber\\
 &\leq 2M_{4} \left(\frac{2}{\eta}e^{-a_\eta|i-j|}\right)^{2}=\frac{8M_4}{\eta^2}e^{-2a_\eta|i-j|}
 =\frac{8M_4}{\eta^2}\rho_\eta^{|i-j|},
\label{eq:anderson-coordinate-main}
\end{align}
which implies that 
\begin{align}
 D_{4,n}
 &\le \frac{8M_4}{\eta^2}
       \sum_{r\in\Zz}(1+|r|)\rho_\eta^{|r|}                 =\frac{8M_4}{\eta^2}
   \left\{1+2\sum_{r=1}^{\infty}(r+1)\rho_\eta^r\right\}                         \nonumber\\
 &=\frac{8M_4}{\eta^2}
   \frac{1+2\rho_\eta-\rho_\eta^2}{(1-\rho_\eta)^2}
 =B_{2}.
\label{eq:anderson-budget-main}
\end{align}

We now verify the NED approximation without leaving the infinite replacement implicit.
For fixed $i$ and $m\ge0$, let
$I_{i,m}=\{i-m,\ldots,i+m\}$ and replace all outside coordinates by an independent copy.
First replace only the finite set
$A_{m,R}=\{j:m<|j-i|\le R\}$ and enumerate it as $j_1,\ldots,j_{N_R}$.
Writing $Y_i^{\{m,R,s\}}$ for the diagonal resolvent observable after the first $s$ replacements,
Minkowski's inequality and the uniform form of \eqref{eq:anderson-coordinate-main} give
\begin{align}
 &\|Y_i-Y_i^{\{m,R\}}\|_4
 \le\sum_{s=1}^{N_R}
       \|Y_i^{\{m,R,s-1\}}-Y_i^{\{m,R,s\}}\|_4                     \le \frac{8M_4}{\eta^2}
       \sum_{j\in A_{m,R}}\rho_\eta^{|i-j|}\le \frac{16M_4}{\eta^2}
       \sum_{r=m+1}^{R}\rho_\eta^r.
\label{eq:anderson-finite-replacement-main}
\end{align}
The sequence  $Y_i^{\{m,R\}}$ is Cauchy in $L_{4}$. By the  completeness of $L_{4}$, there  exists a $Y_i^{\{m\}}$ such that $Y_i^{\{m,R\}}\rightarrow Y_i^{\{m\}}$ in $L_{4}$ as $R\rightarrow\infty$. Letting $R\to\infty$ in
\eqref{eq:anderson-finite-replacement-main}, we have that
\begin{equation}
 \|Y_i-Y_i^{(m)}\|_4
 \le \frac{16M_4}{\eta^2(1-\rho_\eta)}\rho_\eta^{m+1}.
\label{eq:anderson-infinite-replacement-main}
\end{equation}
We define conditional expectation as follows:
\(
 \E'\{Y_i^{\{m\}}\mid\varepsilon_j,\ j\in\Zz\}
 =\E\{Y_i\mid\cF_{i,m}\}.
\)
Conditional Jensen's inequality and \eqref{eq:anderson-infinite-replacement-main} therefore give
\begin{align}
   &\|X_i(z)-\E(X_i(z)\mid\cF_{i,m})\|_4= \|Y_{i}-\E'(Y_i^{\{m\}}\mid\cF_{i,m})\|_4\nonumber\\
   &= \|\E'\left(Y_{i}-Y_i^{\{m\}}|\mathcal E\right)\|_{4}\leq\|Y_{i}-Y_i^{\{m\}}\|_{4}\le \frac{16M_4}{\eta^2(1-\rho_\eta)}\rho_\eta^{m+1}.\label{eq:anderson-ned-main} 
\end{align}

Thus the Anderson field is geometrically $L_4(d)$-NED with $d_{i}=16M_4/[\eta^2(1-\rho_\eta)]$ and $\psi(m)=\rho_\eta^{m+1}$. The long-run covariance series can also be justified directly from the same coordinate profile. By Lemma~\ref{lem:coordinate-covariance} and \eqref{eq:anderson-coordinate-main}, for $h\ge0$,
\begin{align}
 |\Cov\{X_0(z),X_h(z)\}|&\leq\sum_{j\in\Zz}\left\|X_0(z)-X_0^{\{j\}}(z)\right\|_{2}\left\|X_h(z)-X_h^{\{j\}}(z)\right\|_{2}\nonumber\\
 &\le \left(\frac{8M_{4}}{\eta^{2}}\right)^{2}\sum_{j\in\Zz}
\rho_{\eta}^{|j|+|h-j|}    \nonumber\\                
&=\left(\frac{8M_{4}}{\eta^{2}}\right)^{2}\left[\sum_{0\leq j\leq h}\rho_{\eta}^{|j|+|h-j|}+ \sum_{j=-r,r\geq1}\rho_{\eta}^{|j|+|h-j|}+\sum_{j=h+r,r\geq1}\rho_{\eta}^{|j|+|h-j|}\right]\nonumber\\
&=\left(\frac{8M_{4}}{\eta^{2}}\right)^{2}\left[(h+1)\rho_{\eta}^{h}+2\sum_{1}^{\infty}\rho_{\eta}^{h+2r}\right]
=\left(\frac{8M_{4}}{\eta^{2}}\right)^{2}\rho_{\eta}^h\left(h+1+\frac{2\rho_{\eta}^2}{1-\rho_{\eta}^2}\right).
\label{eq:anderson-covariance-main}
\end{align}
Hence
$\sum_h(1+|h|)|\Cov\{X_0(z),X_h(z)\}|<\infty$ and $v_{2}(z)$  is
well defined.  Writing $\gamma_z(h)=\Cov\{X_0(z),X_h(z)\}$. By stationarity and (\ref{eq:anderson-covariance-main}), using $n\le h$, then we have 
\begin{align}
 \left|\sigma_n^2(z)-nv_{2}(z)\right|
 &=\left|n\gamma_z(0)+2\sum_{h=1}^{n-1}(n-h)\gamma_z(h)-n\gamma_z(0)-2n\sum_{h=1}^{\infty}\gamma_z(h)\right|\nonumber\\
 &=\left|-2\sum_{h=1}^{n-1}h\gamma_z(h)-2n\sum_{h=n}^{\infty}\gamma_z(h)\right|\leq
 2\sum_{h=1}^{n-1}h\left|\gamma_z(h)\right|
 +2n\sum_{h=n}^{\infty}\left|\gamma_z(h)\right|\nonumber\\
 &\leq4\sum_{h=1}^{\infty}h|\gamma_z(h)|<\infty,\label{eq:anderson-variance-remainder-main}
\end{align}
for  $v_{2}(z)>0$, then for all sufficiently large $n$, we have 
\begin{equation}
 \sigma_n^2(z)\ge \frac12 n v_{2}(z).
\label{eq:anderson-variance-lower-main}
\end{equation}
(\ref{eq:anderson-infinite-volume-rate}) follows from \ref{thm:p-moment}, \eqref{eq:anderson-resolvent-main}, \eqref{eq:anderson-budget-main}, \eqref{eq:anderson-ned-main}, and \eqref{eq:anderson-variance-lower-main}. 

For (\ref{eq:anderson-finite-volume-rate}), we 
delete the two boundary edges $(0,1)$ and $(n,n+1)$ and denote the resulting operator by
$H_\varepsilon^D$.  Then we have 
\[
 V_n:=H_\varepsilon-H_\varepsilon^D
 =\kappa\bigl(
 |e_0\rangle\langle e_1|+|e_1\rangle\langle e_0|
 +|e_n\rangle\langle e_{n+1}|+|e_{n+1}\rangle\langle e_n|
 \bigr)
\]
and $\|V_n\|_1\le4\kappa$. Let $R^D(z)=(H_\varepsilon^D-z)^{-1}$ and let $P_n$ be the projection onto
$\ell^2(\{1,\ldots,n\})$.  by
$P_nR^D(z)P_n=(H_{\varepsilon,n}-z)^{-1}$, the resolvent identity,
$\|R(z)\|,\|R^D(z)\|\le\eta^{-1}$,  the reverse triangle inequality in $L_2$, we have that 
\begin{align}
  &|\tau_n(z)-\sigma_n(z)|=\left|\|\widetilde S_n(z)\|_{2}-\|S_n(z)\|_{2}\right|\nonumber\\  
&\le\|\widetilde S_n(z)-S_n(z)\|_2\nonumber\\
&\le\left|\Im tr(H_{\varepsilon,n}-z)^{-1}-\sum_{i=1}^{n}\Im (R_{ii}(z)\right|
+\E\left|\Im tr(H_{\varepsilon,n}-z)^{-1}-\sum_{i=1}^{n}\Im (R_{ii}(z)\right|\nonumber\\
&\leq\left|\tr P_n\{R(z)-R^D(z)\}P_n\right|
+\E\left|\tr P_n\{R(z)-R^D(z)\}P_n\right|\nonumber\\
&\le 2\|P_nR(z)V_nR^D(z)P_n\|_1\le \|R(z)\|\,\|V_n\|_1\,\|R^D(z)\|
 \le \frac{8\kappa}{\eta^2}
\label{eq:anderson-sd-comparison-main}
\end{align}

Combining (\ref{eq:anderson-infinite-volume-rate}), \eqref{eq:anderson-variance-lower-main}--\eqref{eq:anderson-sd-comparison-main}, one has $\tau_n(z)/\sigma_n(z)\in[1/2,2]$ for all sufficiently
large $n$. By  Lemma~\ref{lem:app-bounded-perturbation}, letting
$A=S_n(z)$, $B=\widetilde S_n(z)$, $\sigma_A=\sigma_n(z)$, and
$\sigma_B=\tau_n(z)$, yields
\begin{align*}
 \dk\!\left(\frac{\widetilde S_n(z)}{\tau_n(z)},Z\right)
 &\le \dk\!\left(\frac{S_n(z)}{\sigma_n(z)},Z\right)
       +\frac{C\kappa}{\eta^{2}\sigma_n(z)} \\
 &\le \frac{CB_{2}^2}{v_{\mathrm{2}}(z)\sqrt n}
       +\frac{C\kappa}{\eta^2\sqrt{v_{\mathrm{2}}(z)n}}                       \\
 &\le \frac{C}{\sqrt n}
 \left\{
 \frac{B_{2}^2}{v_{\mathrm{2}}(z)}
 +\frac{\kappa}{\eta^2\sqrt{v_{\mathrm{2}}(z)}}
 \right\}.
\end{align*}
This completes the proof of Theorem.
\end{proof}

\begin{proof}[Proof of Theorem \ref{thm:dyadic-sums}]

Obviously, from (\ref{eq:dyadic-state}), we have the following expansions:
\[
 V_i=0.\varepsilon_{i+1}\varepsilon_{i+2}\varepsilon_{i+3}\cdots,
~
 V_{i+1}=2V_i-\lfloor2V_i\rfloor=T(V_i)~\textrm{~and~}
 V_{i}\sim U[0,1).
\]
Since $V_{i}$ is unifrom on $[0,1)$, $\E f_i(V_i)=\int_0^1f_i(x)\,\mathrm dx$, $\E X_{i}=0$ and Holder inequality, we have that 
\begin{equation}
 \|X_i\|_4
 \le \|f_i(V_i)\|_4+|\E f_i(V_i)|\leq 2\|f_{i}(V_{i})\|_{4}
 \le2\left(\int_0^1|f_i(x)|^4\,\mathrm dx\right)^{1/4}.
\label{eq:dyadic-moment-main}
\end{equation}

Fix $r\ge1$ and replace only $\varepsilon_{i+r}$ by an independent copy.  Let
\( h_r=2^{-r}\) and  $E_{r,0}$ and $E_{r,1}$ be the subsets of $[0,1)$ on which the $r$th binary digit equals $0$ and $1$, respectively.  Conditional on the original binary number $V_i=x$: if $x\in E_{r,0}$, then the copied digit equals $1$ with probability $1/2$ and the new number is $x+h_r$; otherwise the number is unchanged; if $x\in E_{r,1}$, then the copied digit equals $0$ with probability $1/2$ and the new number is $x-h_r$; otherwise the number is unchanged. Using  the  one-periodically extension of $f_{i}$, we have for any $r\geq1$, 
\begin{align}
 &\E\left|f_i(V_i)-f_i(V_i^{\{i+r\}})\right|^4 \nonumber\\
 &\quad=\frac12\int_{E_{r,0}}|f_i(x+2^{-r})-f_i(x)|^4\,\mathrm dx +\frac12\int_{E_{r,1}}|f_i(x-2^{-r})-f_i(x)|^4\,\mathrm dx\nonumber\\
 &\le\int_0^1|f_i(x+2^{-r})-f_i(x)|^4\,\mathrm dx\nonumber\\
 &\le \omega_{4,i}^4(2^{-r})
 \le \omega_4^4(2^{-r}).\label{eq:dyadic-digit-integral-main}
\end{align}
For $r\le0$, the coordinate $\varepsilon_{i+r}$ does not occur, thus we can get that 
\begin{equation}
 \|X_i-X_i^{\{i+r\}}\|_4
 \le
 \begin{cases}
  \omega_4(2^{-r}),&r\ge1,\\
  0,&r\le0.
 \end{cases}\label{4.35}
\end{equation}
which implies that 
\begin{equation}
 D_{4,n}=\sum_{r\in \Zz}(1+|r|)\max_{1\leq i\leq n}\|X_{i}-X_{i}^{\{i+r\}}\|_{4}
 \le\sum_{r=1}^{\infty}(r+1)\omega_4(2^{-r})
 =B_{3}.
\label{eq:dyadic-budget-main}
\end{equation}

Denote that $\mathcal{G}_{i,m}=\sigma(\varepsilon_{i+1},\varepsilon_{i+2},\cdots,\varepsilon_{i+m})$, $G_{i,0}=\{\emptyset,\Omega\}$ and $Q_{i,m}=\E(X_{i}|\mathcal{G}_{i,m})$. Then  we have $\E(X_{i}|\mathcal{F}_{i,m})=\E(X_{i}|\mathcal{G}_{i,m})=Q_{i,m}$ and $\mathcal{G}_{i,m}\rightarrow\sigma(\varepsilon_{i+1},\varepsilon_{i+2},\cdots)$ as $m\rightarrow\infty$. Combining with $X_{i}\in L_{4}$, we can get $Q_{i,m}\rightarrow X_{i}$ in $L_{4}$ as $m\rightarrow\infty$. For $r\geq1$, conditional Jensen's inequality  and (\ref{4.35}), we have 
\begin{align}
   \|Q_{i,r}-Q_{i,r-1}\|_{4} &=\|\E(X_{r}|\mathcal{G}_{i,r})-\E(X_{r}|\mathcal{G}_{i,r-1})\|_{4}=\|\E(X_{r}|\mathcal{G}_{i,r})-\E(X_{r}^{\{i+r\}}|\mathcal{G}_{i,r})\|_{4}\nonumber\\
   &=\|\E(X_{r}-X_{r}^{\{i+r\}}|\mathcal{G}_{i,r})\|_{4}
   \leq\|X_{r}-X_{r}^{\{i+r\}}\|_{4}\leq \omega_{4}(2^{-r}).\label{4.37}
\end{align}
For $R>m$, by $(\ref{4.37})$ we have $\|Q_{i,R}-Q_{i,m}\|_{4} \leq\sum_{r=m+1}^{R} \|Q_{i,r}-Q_{i,r-1}\|_{4}\leq\sum_{r=m+1}^{R}\omega_{4}(2^{-r})$, letting $R\rightarrow\infty$, we have that 
\begin{align}
\|X_{i}-\E(X_{i}|\mathcal{F}_{i,m})\|_{4}\leq\sum_{r=m+1}^{\infty}\omega_{4}(2^{-r}):=\psi_{3}(m).\label{4.38}
\end{align}

Thus the sequence is uniformly $L_4(d)$-NED with $\psi(m)=\psi_{3}(m)$ and $d_{i}=1$.  By Tonelli's theorem, we have \begin{align*}
\sum_{m=0}^{\infty}\psi_{3}(m)
=\sum_{m=0}^{\infty}\sum_{r=m+1}^{\infty}\omega_4(2^{-r})  =\sum_{r=1}^{\infty}r\,\omega_4(2^{-r})\leq \sum_{r=1}^{\infty}(r+1)\omega_4(2^{-r})
 \le B_{3}<\infty.
\end{align*}

Let
$a_r=\omega_4(2^{-r})$, $r\ge1$.  For $h\ge0$, a binary coordinate can influence both
$X_i$ and $X_{i+h}$ only if it lies strictly after $i+h$.  Writing that coordinate as
$j=i+h+s$, $s\ge1$, its displacement from $X_i$ is $h+s$ and from $X_{i+h}$ is $s$.
Lemma~\ref{lem:coordinate-covariance} and \eqref{4.35} therefore give
\begin{align}
|\Cov(X_i,X_{i+h})|&\leq\sum_{j\in \mathcal{Z}}\|X_{i}-X_{i}^{\{j\}}\|_{2}\|X_{i+h}-X_{i+h}^{\{j\}}\|_{2}\nonumber\\
 &=\sum_{s=1}^{\infty}\|X_{i}-X_{i}^{\{i+h+s\}}\|_{2}
\|X_{i+h}-X_{i+h}^{\{i+h+s\}}\|_{2}\nonumber\\
&\leq\sum_{s=1}^{\infty}\|X_{i}-X_{i}^{\{i+h+s\}}\|_{4}
\|X_{i+h}-X_{i+h}^{\{i+h+s\}}\|_{4}\le\sum_{s=1}^{\infty}a_{h+s}a_s.\label{eq:dyadic-covariance-main}  
\end{align}

Since all terms are nonnegative,  Tonelli's theorem and the change of variables $r=h+s$ give
\begin{align}
 &\sum_{h=0}^{\infty}(h+1)\sup_i|\Cov(X_i,X_{i+h})|
 \le\sum_{h=0}^{\infty}(h+1)\sum_{s=1}^{\infty}a_{h+s}a_s                      \nonumber \\
 &=\sum_{s=1}^{\infty}a_s\sum_{r=s}^{\infty}(r-s+1)a_r       \le\left(\sum_{s=1}^{\infty}a_s\right)\left(\sum_{r=1}^{\infty}(r+1)a_r\right)\le B_{3}^2.
\label{eq:dyadic-covariance-sum-main}
\end{align}
The negative-lag rows satisfy the same bound after interchanging the two variables.  Applying Theorem \ref{thm:p-moment} and using \eqref{eq:dyadic-moment-main}, \eqref{eq:dyadic-budget-main}, \eqref{4.38}, \eqref{eq:dyadic-covariance-sum-main} and  $v_{0}>0$, we have 
\[
 \dk(W_n,Z)
 \le\frac{CD_{4,n}^2}{v_{0}\sqrt n}
 \le\frac{CB_{3}^2}{v_{0}\sqrt n},
\]
which is \eqref{eq:dyadic-rate}. Finally, if $\omega_4(t)\le Lt^\beta$ and $q=2^{-\beta}$, then
\begin{align*}
 B_{3}
 &\le L\sum_{r=1}^{\infty}(r+1)q^r
 =L\left\{\frac{q}{(1-q)^2}+\frac{q}{1-q}\right\}=L\frac{q(2-q)}{(1-q)^2}.
\end{align*}

\end{proof}

\clearpage
\appendix
\section{Appendix}

In this section, we present the proof of proposition \ref{prop:finite-product} and several appendix lemmas. 

We use the following standard martingale moment bound. If $1<q\le2$ and $\{\xi_j,j\geq1\}$ is a martingale-difference sequence, then
\begin{equation}\label{eq:martingale-vbe-main}
 \left\|\sum_j\xi_j\right\|_q
 \le C_q\left(\sum_j\|\xi_j\|_q^q\right)^{1/q}.
\end{equation}
It follows from Burkholder's inequality and the concavity of $x\mapsto x^{q/2}$; see Hall and Heyde \cite{HallHeyde1980}.

\begin{proof}[Proof of Proposition~\ref{prop:finite-product}]
Let $I$ be uniform on $\{1,\ldots,N\}$ and independent of the original and
copied coordinates. With $\mathcal X=(\eta_1,\ldots,\eta_N)$ and
$\mathcal X'$ obtained from $\mathcal X$ by replacing $\eta_I$ by
$\eta_I'$, let
\(S'=S^{(I)}\), \(W=S/\sigma\), \(W'=S'/\sigma\), \(\Delta=W-W'\), 
\(D=A_I/\sigma\) and \(D^*=|A_I|/\sigma\). 

For any fixed $i$, the interchange $\eta_i$ and  $\eta_i'$ sends
$(S,S^{(i)},A_i,|A_i|)$ to $(S^{(i)},S,-A_i,|A_i|)$, which implies that
\((\mathcal X,\mathcal X',D,D^*)\stackrel d=(\mathcal X',\mathcal X,-D,D^*)\). 
Since $A_I,S-S^{(I)}\in L_p$ and $q=p/2>1$, the products
$D\Delta$ and $D^*\Delta$ belong to $L_q\subset L_1$.

For each $i$, choose a measurable function $h_i$ such that $Y_i=h_i(\eta_1,\ldots,\eta_i)$. By the  martingale-difference property, for almost every $(x_1,\ldots,x_{i-1})$, we have \(\int h_i(x_1,\ldots,x_{i-1},x)\,\mu_i(dx)=0,\)
where $\mu_i$ is the law of $\eta_i$. Hence, conditioning on the original
coordinate vector and integrating only the copied coordinate, \(\E\bigl(Y_i^{(i)}\mid\cG_N\bigr)=\int h_i(\eta_1,\ldots,\eta_{i-1},x)\,\mu_i(dx)=0\)
and \(\E(D\mid\cG_N)=\frac1{N\sigma}\sum_{i=1}^N \E\bigl(Y_i-Y_i^{(i)}\mid\cG_N\bigr)=\frac1{N\sigma}\sum_{i=1}^N Y_i
 =\frac{S}{N\sigma}=\frac{W}{N}\). 

For $j<i$, $Y_j$ is unchanged by replacement of $\eta_i$. Subtracting the
two Doob decompositions and then separating the diagonal term gives \(S-S^{(i)}=\sum_{j=1}^N\bigl(Y_j-Y_j^{(i)}\bigr)
 =\sum_{j=i}^N B_{j,i}\).  \(T:=\sum_{i=1}^N\sum_{j=i}^N A_iB_{j,i}\) and  \( U:=\sum_{i=1}^N\sum_{j=i}^N |A_i|B_{j,i}\).  Lemma~\ref{prop:stein-pair} applies with $\lambda=N^{-1}$. Averaging over $I$ and then conditioning on $\cG_N$ yields
\begin{align*}
 \E(D\Delta\mid\cG_N)&=\frac1N\sum_{i=1}^N
   \E\left\{\frac{A_i}{\sigma}\frac{S-S^{(i)}}{\sigma}
       \;\middle|\;\cG_N\right\}\\
       &=\frac1{N\sigma^2}\sum_{i=1}^N
   \E\left\{A_i\sum_{j=i}^N B_{j,i}\;\middle|\;\cG_N\right\}
 :=\frac1{N\sigma^2}\E(T\mid\cG_N),
 \end{align*}
 and \begin{align*}
 \E(D^*\Delta\mid\cG_N)
 &=\frac1N\sum_{i=1}^N
   \E\left\{\frac{|A_i|}{\sigma}\frac{S-S^{(i)}}{\sigma}
       \;\middle|\;\cG_N\right\}\\
       &=\frac1{N\sigma^2}\sum_{i=1}^N
   \E\left\{|A_i|\sum_{j=i}^N B_{j,i}\;\middle|\;\cG_N\right\}
 :=\frac1{N\sigma^2}\E(U\mid\cG_N).
\end{align*}
Obviously, we have 
\begin{align*}
 \frac{\E T}{N\sigma^2}
 &=\E(D\Delta)
 =\E\{D(W-W')\}
 =\E(DW)-\E(DW')\\
 &=2\E(DW)
 =2\E\{W\E(D\mid\cG_N)\}
 =\frac2N\E W^2
 =\frac2N,
\end{align*}
so that $\E T=2\sigma^2$.  Under interchange of $\eta_i$ and $\eta_i'$, $|A_i|$ is unchanged, while $B_{j,i}$ changes sign for every $j\ge i$.  Therefore
\[
 \E\left(\sum_{j=i}^N|A_i|B_{j,i}\right)=0.
\]

Applying  Lemma~\ref{prop:stein-pair} and using $\E T=2\sigma^2$ and  $\E U=0$, conditional contraction, and
$\|V\|_1\le C\|V\|_q$, we obtain 
\begin{align}
 \dk(W,Z)
 &\le \E\left|1-\frac N2\E(D\Delta\mid\cG_N)\right|
      +2N\E\left|\E(D^*\Delta\mid\cG_N)\right|\notag\\
 &=\frac1{2\sigma^2}
   \E\left|\E T-\E(T\mid\cG_N)\right|
   +\frac2{\sigma^2}\E\left|\E(U\mid\cG_N)\right|\notag\\
 &=\frac1{2\sigma^2}
   \left\|\E(T-\E T\mid\cG_N)\right\|_1
   +\frac2{\sigma^2}\left\|\E(U-\E U\mid\cG_N)\right\|_1\notag\\
 &\le \frac{\|T-\E T\|_q}{2\sigma^2}
      +\frac{2\|U\|_q}{\sigma^2}.
 \label{eq:finite-product-reduction}
\end{align}

Denote  \(T=\sum_{i=1}^N A_i^2+\sum_{j=1}^N\sum_{i<j}A_iB_{j,i}:=T_0+T_1\), \(U=\sum_{i=1}^N|A_i|A_i+\sum_{j=1}^N\sum_{i<j}|A_i|B_{j,i}:=U_0+U_1,\) and \[\cK_i=\sigma(\eta_1,\ldots,\eta_i,\eta_1',\ldots,\eta_i')~\operatorname{and}~\nu_i=\E(Y_i^2\mid\cG_{i-1}).
\]
Conditionally on $\cK_{i-1}$, $Y_i$ and $Y_i^{(i)}$ are independent copies
with conditional mean zero and common conditional second moment $\nu_i$.
Consequently,
\begin{align*}
 \E(A_i^2\mid\cK_{i-1})
 &=\E\left\{\left(Y_i-Y_i^{(i)}\right)^2\mid\cK_{i-1}\right\}\\
 &=\E(Y_i^2\mid\cK_{i-1})
   +\E\left\{\left(Y_i^{(i)}\right)^2\mid\cK_{i-1}\right\}
   -2\E(Y_iY_i^{(i)}\mid\cK_{i-1})\\
 &=\nu_i+\nu_i
   -2\E(Y_i\mid\cK_{i-1})
      \E(Y_i^{(i)}\mid\cK_{i-1})
 =2\nu_i.
\end{align*}
Thus $M_i=A_i^2-2\nu_i$ is a martingale difference with respect to
$\{\cK_i,i\geq1\}$. Since $2q=p$, conditional Jensen's inequality and replacement invariance
give
\begin{align*}
 \|M_i\|_q
 &\le \|A_i^2\|_q+2\|\nu_i\|_q
 =\|A_i\|_{2q}^2
   +2\left\|\E(Y_i^2\mid\cG_{i-1})\right\|_q\\
 &\le \bigl(\|Y_i\|_p+\|Y_i^{(i)}\|_p\bigr)^2
   +2\|Y_i^2\|_q
 =4a_i^2+2a_i^2
 =6a_i^2,
\end{align*}
which combining with  (\ref{eq:martingale-vbe-main}), we can get 
\begin{align}
 \left\|\sum_{i=1}^N M_i\right\|_q \le C_q\left(\sum_{i=1}^N\|M_i\|_q^q\right)^{1/q}\le C_p\left(\sum_{i=1}^N a_i^{2q}\right)^{1/q}
 =C_p\left(\sum_{i=1}^N a_i^p\right)^{2/p}=C_p A_{N,p}.\label{4.8}
\end{align}

Define the Doob projection $P_rV=\E(V\mid\cG_r)-\E(V\mid\cG_{r-1})$. Since  $\nu_i$ is 
$\cG_{i-1}$-measurable, 
\begin{align*}
 \sum_{i=1}^N(\nu_i-\E\nu_i)
 &=\sum_{i=1}^N\sum_{r=1}^{i-1}P_r\nu_i
 =\sum_{r=1}^{N-1}\sum_{i=r+1}^N P_r\nu_i
 =\sum_{r=1}^{N-1}P_r\left(\sum_{i=r+1}^N\nu_i\right).
\end{align*}
For $r<i$, let $\nu_i^{(r)}$ be the $r$th-coordinate replacement of the
measurable function representing $\nu_i$. The replacement identity for a
Doob projection and the common-$\eta_i$ kernel representation give
\begin{align*}
 \|P_r\nu_i\|_q
 &=\left\|\E(\nu_i-\nu_i^{(r)}\mid\cG_r)\right\|_q
 \le\|\nu_i-\nu_i^{(r)}\|_q\\
 &\le\left\|Y_i^2-(Y_i^{(r)})^2\right\|_q
 =\left\|\left(Y_i+Y_i^{(r)}\right)\left(Y_i-Y_i^{(r)}\right)\right\|_q\\
 &\le\left(\|Y_i\|_p+\|Y_i^{(r)}\|_p\right)
       \|Y_i-Y_i^{(r)}\|_p
 =2a_i b_{i,r},
\end{align*}
combining with  \eqref{eq:martingale-vbe-main} deduce that 
\begin{align}
 &\left\|\sum_{i=1}^N(\nu_i-\E\nu_i)\right\|_q
 \le C_q\left\{\sum_{r=1}^{N-1}
   \left\|P_r\left(\sum_{i=r+1}^N\nu_i\right)\right\|_q^q
   \right\}^{1/q}\nonumber\\
 &\le C_q\left\{\sum_{r=1}^{N-1}
   \left(\sum_{i=r+1}^N\|P_r\nu_i\|_q\right)^q
   \right\}^{1/q}
 \le C_p\left\{\sum_{r=1}^{N-1}
   \left(\sum_{i=r+1}^N a_i b_{i,r}\right)^q
   \right\}^{1/q}\nonumber\\
 &=C_p\left\{\sum_{r=1}^{N-1}
   \left(\sum_{i>r} a_i b_{i,r}\right)^{p/2}
   \right\}^{2/p}
 =C_p C_{N,p}.\label{4.9}
\end{align}
Further, since 
\begin{align*}
 T_0-\E T_0
 &=\sum_{i=1}^N\{A_i^2-\E A_i^2\}\\
 &=\sum_{i=1}^N\{A_i^2-2\nu_i\}
   +2\sum_{i=1}^N\{\nu_i-\E\nu_i\}
 =\sum_{i=1}^N M_i+2\sum_{i=1}^N(\nu_i-\E\nu_i),
\end{align*}
which combining with (\ref{4.8}) and (\ref{4.9}) implies that 
\begin{equation}\label{eq:T0-final}
 \|T_0-\E T_0\|_q
 \le C_p\bigl( A_{N,p}+ C_{N,p}\bigr).
\end{equation}

Obviously, $A_i$ is
$\cK_{j-1}$-measurable for $i<j$. If
$Y_j=h_j(\eta_1,\ldots,\eta_j)$, then
\begin{align*}
 \E(Y_j\mid\cK_{j-1})
 &=\int h_j(\eta_1,\ldots,\eta_{j-1},x)\,\mu_j(dx)=0,\\
 \E(Y_j^{(i)}\mid\cK_{j-1})
 &=\int h_j(\eta_1,\ldots,\eta_{i-1},\eta_i',
             \eta_{i+1},\ldots,\eta_{j-1},x)\,\mu_j(dx)=0.
\end{align*}
Define $T_1=\sum_{j=1}^N\sum_{i<j}A_iB_{j,i}:=\sum_{j=1}^N R_j$, then we have 
\begin{align*}
 \E(R_j\mid\cK_{j-1})=\sum_{i<j}A_i\E(B_{j,i}\mid\cK_{j-1})=\sum_{i<j}A_i
   \{\E(Y_j\mid\cK_{j-1})-\E(Y_j^{(i)}\mid\cK_{j-1})\}=0.
\end{align*}
Hence, $\{R_j,\cK_j,j\geq 1\}$ is a also martingale-difference sequence,  which combining with  Minkowski's, Hölder's, Burkholder's inequalities and  $1/q=1/p+1/p$, 
\begin{align*}
 \|T_1\|_q&\le C_q\left(\sum_{j=1}^N\|R_j\|_q^q\right)^{1/q}\leq C_p\left[\sum_{j=1}^N\left(\sum_{i<j}\|A_iB_{j,i}\|_q\right)^q\right]^{1/q}\\ 
   &\le C_p\left[\sum_{j=1}^N\left(\sum_{i<j}\|A_i\|_p\|B_{j,i}\|_p\right)^q\right]^{1/q}\leq C_p\left\{\sum_{j=1}^N
   \left(\sum_{i<j}a_i b_{j,i}\right)^q\right\}^{1/q}\\
   &=C_p\left\{\sum_{j=1}^N\left(\sum_{i<j}a_i b_{j,i}\right)^{p/2}\right\}^{2/p}=C_p  B_{N,p}.
\end{align*}
Combining with \eqref{eq:T0-final} and $\E T_{1}=0$,
\begin{equation}\label{eq:T-final}
 \|T-\E T\|_q
 \le C_p\bigl( A_{N,p}+ B_{N,p}+C_{N,p}\bigr).
\end{equation}

Conditionally on $\cK_{i-1}$, the pair $(Y_i,Y_i^{(i)})$ is exchangeable;
therefore $A_i=Y_i-Y_i^{(i)}$ is conditionally symmetric and
\(\E(|A_i|A_i\mid\cK_{i-1})=0.\)
The summands of $U_0$ are martingale differences, and
\begin{align*}
 \|U_0\|_q
 &\le C_q\left\{\sum_{i=1}^N
      \||A_i|A_i\|_q^q\right\}^{1/q}
 =C_q\left\{\sum_{i=1}^N\|A_i\|_p^p\right\}^{1/q}\le C_p\left(\sum_{i=1}^N a_i^p\right)^{2/p}
 =C_p A_{N,p}.
\end{align*}
The same argument used to bound  $\|T_{1}\|_{q}$ gives
\( \|U_1\|_q\leq C_p B_{N,p}\).
Therefore, 
\begin{equation}\label{eq:U-final}
 \|U\|_q\le C_p\bigl( A_{N,p}+ B_{N,p}\bigr).
\end{equation}
Substitution of \eqref{eq:T-final} and \eqref{eq:U-final} into
\eqref{eq:finite-product-reduction} gives \eqref{eq:finite-product}.
\end{proof}

Let $\eta_1,\ldots,\eta_N$ be independent random elements with laws $\mu_1,\ldots,\mu_N$.  Let $\eta_1',\ldots,\eta_N'$ be an independent copy, and set
\[
 \cG_j=\sigma(\eta_1,\ldots,\eta_j)~\textrm{and}~ \cG_0=\{\varnothing,\Omega\}.
\]
For a measurable functional $V=V(\eta_1,\ldots,\eta_N)$, write $V^{\{i\}}$ for the variable obtained by replacing only $\eta_i$ by $\eta_i'$.  For distinct $i,j$, write $V^{\{i,j\}}=(V^{\{i\}})^{\{j\}}=(V^{\{j\}})^{\{i\}}$.  Define
\[
 P_jV=\E(V\mid\cG_j)-\E(V\mid\cG_{j-1}).
\]

\begin{lemma}\label{lem:app-projection-replacement}
If $V\in L_q$ for some $q\ge1$, then
\begin{equation}\label{eq:app-projection-replacement}
 P_jV=\E(V-V^{\{j\}}\mid\cG_j),
 \qquad
 \|P_jV\|_q\le\|V-V^{\{j\}}\|_q.
\end{equation}
The same conclusion holds when $V$ is only a function of $\eta_1,\ldots,\eta_r$ with $r\ge j$.
\end{lemma}

\begin{proof}
We first assume that $V$ is bounded.  A version of the conditional expectation given $\cG_j$ is
\begin{align*}
\E(V\mid\cG_j)= Q_j(\eta_1,\ldots,\eta_j)=\int V(\eta_1,\ldots,\eta_j,x_{j+1},\ldots,x_N)
    \prod_{r=j+1}^N\mu_r(\dd x_r).
\end{align*}

For the replaced variable, conditioning on $\cG_j$ leaves $\eta_j'$ and all coordinates after $j$ to be integrated out.  Hence
\(\E(V^{\{j\}}\mid\cG_j)=\int Q_j(\eta_1,\ldots,\eta_{j-1},x_j)\mu_j(\dd x_j)=\E(V\mid\cG_{j-1})\).
Subtracting gives the first identity in \eqref{eq:app-projection-replacement}.  Conditional Jensen's inequality yields
\[
 |P_jV|^q
 =\left|\E(V-V^{\{j\}}\mid\cG_j)\right|^q
 \le\E(|V-V^{\{j\}}|^q\mid\cG_j).
\]
Taking expectations and $q$th roots gives the norm bound.

For a general $V\in L_q$, let $V_K=(-K)\vee(V\wedge K)$.  The bounded result applies to $V_K$.  Since $V_K\to V$ and $V_K^{\{j\}}\to V^{\{j\}}$ in $L_q$, conditional expectation is an $L_q$ contraction, and each side of \eqref{eq:app-projection-replacement} converges in $L_q$.  This proves the result.  If $V$ is $\cG_r$-measurable, the product kernel stops at coordinate $r$, and the same proof applies above.
\end{proof}

\begin{lemma}\label{lem:app-common-future}
Let $A=A(\eta_1,\ldots,\eta_r)\in L_q$, for $i\le j\le r$ and
$Q_j=\E(A\mid\cG_j)$.  Let $Q_j^{\{i\}}$ denote replacement of the $i$th coordinate in the measurable function representing $Q_j$.  Then
\begin{equation}\label{eq:app-common-future}
 \|Q_j-Q_j^{\{i\}}\|_q\le\|A-A^{\{i\}}\|_q.
\end{equation}
If $A\in L_4$, $R=\E(A^2\mid\cG_{r-1})$, and $R^{\{i\}}$ is its coupled version, then
\begin{equation}\label{eq:app-common-future-square}
 \|R-R^{\{i\}}\|_2
 \le(\|A\|_4+\|A^{\{i\}}\|_4)\|A-A^{\{i\}}\|_4.
\end{equation}

\end{lemma}

\begin{proof}
Since $Q_{j}=\E(A|\mathcal{G}_{j}\vee \sigma(\eta'_{i}))$ and
 \begin{align*}
 Q_{j}^{\{i\}}&=\E(A^{\{i\}}|\mathcal{G}_{j}\vee \sigma(\eta'_{i}))    \nonumber\\
 &=\int A(\eta_{1},\cdots,\eta_{i-1},\eta'_{i},\eta_{i+1},\cdots,\eta_{j},x_{j+1},\cdots,x_{r})\prod_{k=j+1}^{N}\mu_{k}(dx_{k}).
 \end{align*}
Hence, by condition Jensen's  inequality, we obtain for any $q\geq1$, 
 \begin{align*}
 \|Q_{j}- Q_{j}^{\{i\}}\|_{q}^{q}&=\E\left|\E\left[\left(A-A^{\{i\}}\right)|\mathcal{G}_{r-1}\vee \sigma(\eta'_{i})\right]\right|^{q} \nonumber\\
 &\leq\E\left\{\E\left[\left|A-A^{\{i\}}\right|^{q}|\mathcal{G}_{r-1}\vee \sigma(\eta'_{i})\right]\right\}
 =\E\left|A-A^{\{i\}}\right|^{q}.
 \end{align*}

Apply the same argument with $A^2$ in place of $A$ to obtain the first inequality in \eqref{eq:app-common-future-square}.  By Holder's inequality, we can obtain  
\begin{align*}
 \|R-R^{\{i\}}\|_{2}&=\|\E\left[A^{2}-(A^{\{i\}})^{2}|\mathcal{G}_{j}\vee \sigma(\eta'_{i})\right]\|_{2}\nonumber\\
 &\leq\|A^2-(A^{\{i\}})^2\|_2
 =\|(A+A^{\{i\}})(A-A^{\{i\}})\|_2\\
 &\le\|A+A^{\{i\}}\|_4\|A-A^{\{i\}}\|_4\le(\|A\|_4+\|A^{\{i\}}\|_4)\|A-A^{\{i\}}\|_4,
\end{align*}
which implies  (\ref{eq:app-common-future-square}) holds.
\end{proof}

\begin{lemma}\label{lem:app-lower-semicontinuity}
Let $V_m\to V$ in probability and  $G$ be a continuous distribution function.  Then
\begin{equation}\label{eq:app-lower-semicontinuity}
 \sup_x|\Pp(V\le x)-G(x)|
 \le\liminf_{m\to\infty}\sup_x|\Pp(V_m\le x)-G(x)|.
\end{equation}
\end{lemma}

\begin{proof}
 For every $x$ and every $\varepsilon>0$,
\(
 \ind\{V\le x\}
 \le\liminf_m\ind\{V_m\le x+\varepsilon\},
\)
so Fatou's lemma gives
\(
 \Pp(V\le x)
 \le\liminf_m\Pp(V_m\le x+\varepsilon).
\)
Similarly,
\(
 \Pp(V\le x)
 \ge\limsup_m\Pp(V_m\le x-\varepsilon).
\)
If
\(
 d_m=\sup_y|\Pp(V_m\le y)-G(y)|,
\)
then
\(
 G(x-\varepsilon)-\limsup_m d_m
 \le\Pp(V\le x)
 \le G(x+\varepsilon)+\limsup_m d_m.
\)
Letting $\varepsilon\rightarrow0$ and using continuity of $G$ yields
\[
 |\Pp(V\le x)-G(x)|\le\limsup_m d_m.
\]
Taking the supremum over $x$, we can get (\ref{eq:app-lower-semicontinuity}).
\end{proof}

\begin{lemma}\label{lem:ignn-banach}
The normed space $\ell^\infty(L_4)$ is complete.
\end{lemma}

\begin{proof}
Let $\{y^{(k)}, k\ge1\}$ be Cauchy in $\|\cdot\|_{4,\infty}$.  For every fixed $i$, the sequence $\{y_i^{(k)}\}$ is Cauchy in $L_4$, because
\(\|y_i^{(k)}-y_i^{(\ell)}\|_4\le\|y^{(k)}-y^{(\ell)}\|_{4,\infty}.
\)
Since $L_4$ is complete, there exists $y_i\in L_4$ such that
$y_i^{(k)}\to y_i$ in $L_4$.  Fix $\varepsilon>0$ and choose $K$ such that for $k,\ell\ge K$
\(
 \sup_i\|y_i^{(k)}-y_i^{(\ell)}\|_4\leq\varepsilon.
\)
Letting $\ell\to\infty$ for each fixed $i$ gives for $k\ge K$
\(\|y_i^{(k)}-y_i\|_4\le\varepsilon\). Taking the supremum over $i$,
\(
 \|y^{(k)}-y\|_{4,\infty}\le\varepsilon.
\)
For  $k\ge K$, we also obtain 
\(
 \|y\|_{4,\infty}
 \le\|y-y^{(k)}\|_{4,\infty}
   +\|y^{(k)}\|_{4,\infty}<\infty.
\)
Thus $y\in\ell^\infty(L_4)$ and $y^{(k)}\to y$ in the norm.
\end{proof}

\begin{lemma}\label{lem:app-bounded-perturbation}
Let $X_{1},X_{2}$ be centered random variables with positive standard deviations $\sigma_1,\sigma_2$.  Suppose $|X_{1}-X_{2}|\le a$ almost surely and $\sigma_2/\sigma_1\in[1/2,2]$.  Then
\begin{equation}\label{eq:app-bounded-perturbation}
 \dk(X_{2}/\sigma_2,Z)
 \le\dk(X_{1}/\sigma_1,Z)+\frac{a}{\sigma_1}.
\end{equation}
\end{lemma}

\begin{proof}
For every $x$,
\(
 \Pp\left(X_{1}\le\sigma_1x-a\right)
 \le\Pp(X_{2}\le\sigma_1x)
 \le\Pp\left(X_{1}\le\sigma_1x+a\right),
\)
implies
\(
 \dk(X_{2}/\sigma_1,Z)
 \le\dk(X_{1}/\sigma_1,Z)+a/(\sqrt{2\pi}\sigma_1).
\)
Moreover,
\begin{align*}
 \dk(X_{2}/\sigma_2,Z)
 &=\sup_x\left|\Pp(X_{2}/\sigma_1\le x\sigma_2/\sigma_1)-\Phi(x)\right|\\
 &\le\dk(X_{2}/\sigma_1,Z)
  +\sup_x\left|\Phi(x\sigma_2/\sigma_1)-\Phi(x)\right|.
\end{align*}
By the reverse triangle inequality in $L_2$,
\[
 |\sigma_2-\sigma_1|\le\|X_{2}-X_{1}\|_2\le a.
\]
By the  mean-value theorem,
\[
 \sup_x|\Phi(x\sigma_2/\sigma_1)-\Phi(x)|
 \le \sup_{x}\phi(s)|x|\frac{|\sigma_2-\sigma_1|}{\sigma_1}\leq C\frac{|\sigma_2-\sigma_1|}{\sigma_1}\le \frac{a}{\sigma_1},
\]
where $s$ is between $x$ and $x\sigma_{2}/\sigma_{1}$. This complete the proof. 
\end{proof}

\begin{lemma}\label{lem:app-window-replacement}
Let $\{\eta_k:k\in J\}$ be a family of  independent random varables, let
$K\subset J$ be finite and
\(
  \mathcal H=\sigma(\eta_k:k\in K).
\)
For $V=\{V(\eta_{k},k\in J)\}\in L_q$, where $1\leq q<\infty$, denote 
\(
  Q=Q(\eta_K)=\E(V\mid\mathcal H).
\)
If $j\in K$, let $Q^{\{j\}}$ be obtained by replacing $\eta_j$
by an independent copy $\eta'_j$. Then
\[
  \|Q-Q^{\{j\}}\|_q
  \le
  \|V-V^{\{j\}}\|_q.
\]
If $j\notin K$, then $Q^{\{j\}}=Q$ almost surely.
\end{lemma}

\begin{proof}
Let
\(Q= \E[V|\mathcal{H}\vee\sigma(\eta'_{j})],\)
whereas, for $j\in K$,
\( Q^{\{j\}}= \E[V^{\{j\}}|\mathcal{H}\vee\sigma(\eta'_{j})].\)
 Jensen's inequality and the invariance of the product law give
\begin{align*}
   &\|Q-Q^{\{j\}}\|_{q}
 =\left\{\E\left|
 \E\left[\left(V-V^{\{j\}}\right)|\mathcal{H}\vee\sigma(\eta'_{j})\right]\right|^{q}\right\}^{1/q}\nonumber\\
 &\leq \left\{\E|V-V^{\{j\}}|^{q}\right\}^{1/q}=\|V-V^{\{j\}}\|_{q}.  
\end{align*}
If $j\notin K$, the kernel $Q(\eta_K)$ does not use $\eta_j$,
and therefore $Q^{\{j\}}=Q$.
\end{proof}

\begin{lemma}\label{lem:app-young}
Let $1\le s\le\infty$, $u\in\ell_s(\mathbb Z)$ and
$v\in\ell_1(\mathbb Z)$. Then
\[
 \|u*v\|_{\ell_s}
 \le
 \|u\|_{\ell_s}\|v\|_{\ell_1}.
\]
The same conclusion holds for the reflected convolution
$\sum_r u_{j+r}v_r$.
\end{lemma}

\begin{proof}
For finitely supported $v$, Minkowski's inequality in $\ell_s$ implies
\begin{align}
 \|u*v\|_{\ell_s}=\left\|\sum_rv_r u_{\cdot-r}\right\|_{\ell_s}\le\sum_r|v_r|\|u_{\cdot-r}\|_{\ell_s}=\|u\|_{\ell_s}\sum_r|v_r|=\|u\|_{\ell_s}\|v\|_{\ell_1}.\label{eq:app-young}
\end{align}
For general $v\in\ell_1$, truncate $v$ to $v^{(M)}=v\ind\{|r|\le M\}$.  The preceding bound shows that $u*v^{(M)}$ is Cauchy in $\ell_s$, because
\[
 \|u*(v^{(M)}-v^{(L)})\|_{\ell_s}
 \le\|u\|_{\ell_s}\|v^{(M)}-v^{(L)}\|_{\ell_1}.
\]
Its limit is the convolution $u*v$, and \eqref{eq:app-young} follows.  Reflection is an isometry of $\ell_s$ and $\ell_1$, so the reflected form has the same bound.
\end{proof}

\begin{lemma}\label{lem:coordinate-covariance}
Let $\{\eta_j:j\in J\}$ be a finite or countable family of independent random elements.  Let $F,G\in L_2$ be centered and measurable with respect to the product sigma-field. Let $F^{\{j\}}$ and $G^{\{j\}}$ denote replacement of the $j$th coordinate by an independent copy.  If
\[
 \sum_{j\in J}
 \|F-F^{\{j\}}\|_2\,
 \|G-G^{\{j\}}\|_2<\infty,
\]
then
\begin{equation}\label{eq:coordinate-covariance}
 |\Cov(F,G)|
 \le
 \sum_{j\in J}
 \|F-F^{\{j\}}\|_2\,
 \|G-G^{\{j\}}\|_2.
\end{equation}
\end{lemma}

\begin{proof}
We first consider $J=\{1,\ldots,N\}$, where $N$ is finite. Let 
\[
 \mathcal H_j=\sigma(\eta_1,\ldots,\eta_j),
~\textrm{and}~
 P_jV=\E(V\mid\mathcal H_j)-\E(V\mid\mathcal H_{j-1}).
\]
Since $F$ and $G$ are centered,
\(F=\sum_{j=1}^NP_jF\) and \(G=\sum_{j=1}^NP_jG\) in $L_2$.  If $r<s$, then $P_rF$ is $\mathcal H_{s-1}$-measurable and
$\E(P_sG\mid\mathcal H_{s-1})=0$.  Therefore
\[
 \E(P_rF\,P_sG)
 =\E\{P_rF\,\E(P_sG\mid\mathcal H_{s-1})\}=0.
\]
The same argument with $F$ and $G$ interchanged handles $s<r$. Hence by Cauchy--Schwarz's inequality and Lemma \ref{lem:app-projection-replacement}
\begin{align*}
 \left|\Cov(F,G)\right|
 &= \left|\E(FG)\right|
\leq\sum_{r=1}^N\sum_{s=1}^N\left|\E(P_rF\,P_sG)\right|=\sum_{j=1}^N\left|\E(P_jF\,P_jG)\right|\nonumber\\
&\leq\sum_{j=1}^N\|P_jF\|_2\|P_jG\|_2\leq\sum_{j=1}^N\|F-F^{\{j\}}\|_2\|G-G^{\{j\}}\|_2.
\end{align*}

This proves \eqref{eq:coordinate-covariance} in the finite case. Now let $J$ be countable. Choose an enumeration $J=\{j_1,j_2,\ldots\}$,set
\(
 \mathcal H_m=\sigma(\eta_{j_1},\ldots,\eta_{j_m})\),
 \(F_m=\E(F\mid\mathcal H_m)\) and \(G_m=\E(G\mid\mathcal H_m)\).
Martingale convergence gives
\(
 F_m\rightarrow F\) and 
\(G_m\rightarrow G\) in \(L_2\), as $m\rightarrow\infty$,  implies that 
\begin{align*}
 |\Cov(F_m,G_m)-\Cov(F,G)|
 &\le |\E\{(F_m-F)G_m\}|
      +|\E\{F(G_m-G)\}|\\
 &\le\|F_m-F\|_2\|G_m\|_2
      +\|F\|_2\|G_m-G\|_2
 \rightarrow0.
\end{align*}
The   finite-coordinate inequality and conditional contraction, 
letting  $m\to\infty$ and use monotone convergence of the nonnegative series, we have 
\begin{align*}
|\Cov(F,G)|\leq \sum_{r=1}^{\infty}\|F-F^{\{j_r\}}\|_2\|G-G^{\{j_r\}}\|_2=\sum_{j\in J}\|F-F^{\{j\}}\|_2\|G-G^{\{j\}}\|_2.
\end{align*}
 \end{proof}

\begin{lemma}\label{lem:ignn-finite-propagation}
For every $r\ge1$ and $i\in\Zz$, the variable $Y_i^{(r)}$ is measurable with respect to
\[
 \sigma(\varepsilon_j:|j-i|\le r-1)=\cF_{i,r-1}.
\]
\end{lemma}

\begin{proof}
For $r=1$,
\[
 Y_i^{(1)}=G(b_i+\varepsilon_i),
\]
which is $\cF_{i,0}$-measurable.  Suppose the assertion holds at level $r$.  Then
\[
 Y_i^{(r+1)}
 =G\!\left(b_i+\varepsilon_i+
  \lambda\{\pi Y_{i-1}^{(r)}+(1-\pi)Y_{i+1}^{(r)}\}\right).
\]
By the induction hypothesis, $Y_{i-1}^{(r)}$ depends only on coordinates
$j$ satisfying
\[
 |j-(i-1)|\le r-1,
\]
which implies $|j-i|\le r$.  The same is true for $Y_{i+1}^{(r)}$.  Together with $\varepsilon_i$, all coordinates entering $Y_i^{(r+1)}$ is $\cF_{i,r}$ measurable.  This completes the induction.
\end{proof}

\begin{lemma} \label{lemma A.10}
For the Anderson Hamiltonian $H_\varepsilon$ and the parameters
$z=E+\mathrm{i}\eta$ and $a_\eta$ in Section~3.2, for every  $i,j\in\Zz$, we have 
\begin{align}
 |R_{ij}(z)|\le \frac2\eta e^{-a_\eta|i-j|}.
 \label{eq:anderson-ct-app}
\end{align}
\end{lemma}

\begin{proof}
For fixed  $j\in\Zz$, $a>0$ and $L\in\mathbb N$, let
\[
 \varphi_{j,L}(k)=\min\{|k-j|,L\},
~\textrm{and}~
 (M_{a,j,L}u)_k=e^{a\varphi_{j,L}(k)}u_k.
\]
Then $\|M_{a,j,L}\|\le e^{aL}$ and
$\|M_{a,j,L}^{-1}\|\le1$. Both operators preserve
$\mathcal D(H_\varepsilon)$, because they are bounded diagonal
multipliers commuting with the potential. More explicitly, for $u\in\mathcal D(H_\varepsilon)$, we have that 
\[
 \sum_{k\in\Zz}
 |\varepsilon_k(M_{a,j,L}^{\pm1}u)_k|^2
 \le e^{2aL}\sum_{k\in\Zz}|\varepsilon_k u_k|^2.
\]
Thus the conjugation below is well defined on the same domain even
when the potential is unbounded. Let $(S_\pm u)_k=u_{k\mp1}$. Since $\varphi_{j,L}$ is
$1$-Lipschitz, direct calculation gives
\begin{align*}
 (M_{a,j,L}S_\pm M_{a,j,L}^{-1}u)_k=e^{a\{\varphi_{j,L}(k)-\varphi_{j,L}(k\mp1)\}}u_{k\mp1}
 \end{align*}
 and \begin{align*}
 \|M_{a,j,L}S_\pm M_{a,j,L}^{-1}-S_\pm\|
 &\le\sup_{k\in\Zz}
 \left|e^{a\{\varphi_{j,L}(k)-\varphi_{j,L}(k\mp1)\}}-1\right|
 \le e^a-1.
\end{align*}
The diagonal potential cancels under conjugation. Consequently,
$K_{a,j,L}:=M_{a,j,L}H_\varepsilon M_{a,j,L}^{-1}-H_\varepsilon$,
initially defined on $\mathcal D(H_\varepsilon)$, extends to a bounded
operator satisfying
\begin{equation}\label{eq:anderson-conjugation-difference-app}
 \|K_{a,j,L}\|\le2\kappa(e^a-1).
\end{equation}
Taking $a=a_\eta=\log(1+\eta/(4\kappa))$, we obtain
\(
 \|K_{a_\eta,j,L}R(z)\|
 \le\frac{2\kappa(e^{a_\eta}-1)}\eta
 =\frac12\) and \( \|(I+K_{a_\eta,j,L}R(z))^{-1}\|
 \le\sum_{r=0}^{\infty}2^{-r}=2.
\)
On $\mathcal D(H_\varepsilon)$, we get 
\begin{align*}
 M_{a_\eta,j,L}(H_\varepsilon-z)M_{a_\eta,j,L}^{-1}
 &=H_\varepsilon-z+K_{a_\eta,j,L}\\
 &=(I+K_{a_\eta,j,L}R(z))(H_\varepsilon-z),
\end{align*}
which implies that 
\begin{equation}\label{eq:anderson-conjugated-resolvent-app}
 M_{a_\eta,j,L}R(z)M_{a_\eta,j,L}^{-1}
 =R(z)(I+K_{a_\eta,j,L}R(z))^{-1},
\end{equation}
and hence
\(
 \|M_{a_\eta,j,L}R(z)M_{a_\eta,j,L}^{-1}\|
 \le\|R(z)\|\,
     \|(I+K_{a_\eta,j,L}R(z))^{-1}\|
 \le\frac2\eta.
\)
Since $\varphi_{j,L}(j)=0$, we have
$M_{a_\eta,j,L}^{-1}e_j=e_j$. Taking matrix elements gives
\begin{align*}
 e^{a_\eta\varphi_{j,L}(i)}|R_{ij}(z)|
 &=\left|\left\langle e_i,
 M_{a_\eta,j,L}R(z)M_{a_\eta,j,L}^{-1}e_j
 \right\rangle\right|\\
 &\le\|M_{a_\eta,j,L}R(z)M_{a_\eta,j,L}^{-1}\|
 \le\frac2\eta.
\end{align*}
For fixed $i,j$, choosing $L\ge\max\{1,|i-j|\}$ gives
\eqref{eq:anderson-ct-app}. 
\end{proof}

\begin{lemma}\label{A.11}
Under the assumptions of Section~3.2, fix $j\in\Zz$ and let
$\varepsilon_j'$ be a copy of $\varepsilon_j$, independent of the
original potential. Define
\(
 P_j u=\langle e_j,u\rangle e_j\), \(H_\varepsilon^{\{j\}}
 =H_\varepsilon+(\varepsilon_j'-\varepsilon_j)P_j\) and 
\(R^{\{j\}}(z)=(H_\varepsilon^{\{j\}}-z)^{-1}\).
Then for any $i\in\Zz$
\begin{align}
 R(z)-R^{\{j\}}(z)
 &=(\varepsilon_j'-\varepsilon_j)
   R(z)P_jR^{\{j\}}(z),
 \label{eq:anderson-rank-one-operator-app}\\
 R_{ii}(z)-R_{ii}^{\{j\}}(z)
 &=(\varepsilon_j'-\varepsilon_j)
   R_{ij}(z)R_{ji}^{\{j\}}(z).
 \label{eq:anderson-rank-one-diagonal-app}
\end{align}
\end{lemma}

\begin{proof}
For each realization, $(\varepsilon_j'-\varepsilon_j)P_j$ is a
bounded self-adjoint rank-one operator. Thus
$H_\varepsilon^{\{j\}}$ is self-adjoint on
$\mathcal D(H_\varepsilon)$, and both resolvents are well defined.
The resolvent identity gives
\begin{align*}
 R(z)-R^{\{j\}}(z)
 &=R(z)\bigl\{(H_\varepsilon^{\{j\}}-z)
             -(H_\varepsilon-z)\bigr\}R^{\{j\}}(z)\\
 &=R(z)(H_\varepsilon^{\{j\}}-H_\varepsilon)R^{\{j\}}(z)\\
 &=(\varepsilon_j'-\varepsilon_j)R(z)P_jR^{\{j\}}(z),
\end{align*}
which proves \eqref{eq:anderson-rank-one-operator-app}. Since
\(
 P_jR^{\{j\}}(z)e_i
 =\langle e_j,R^{\{j\}}(z)e_i\rangle e_j
 =R_{ji}^{\{j\}}(z)e_j,
\)
we obtain
\begin{align*}
 R_{ii}(z)-R_{ii}^{\{j\}}(z)
 &=(\varepsilon_j'-\varepsilon_j)
   \langle e_i,R(z)P_jR^{\{j\}}(z)e_i\rangle\\
 &=(\varepsilon_j'-\varepsilon_j)
   R_{ij}(z)R_{ji}^{\{j\}}(z).
\end{align*}
This completes proof of \eqref{eq:anderson-rank-one-diagonal-app}.
\end{proof}

\end{document}